\documentclass[a4paper,11pt]{amsart}
\usepackage{graphicx,array,booktabs,amsmath,amssymb,amsfonts,mathtools,cases,varwidth}
\usepackage{bm}

\usepackage[mathstyleoff]{breqn}

\usepackage[margin=1in]{geometry}

\usepackage{array}
\usepackage{amsthm}
\usepackage{tikz-cd, mathrsfs, mathtools}
\usepackage[all]{xy}
\usepackage{multirow}
\usepackage{quiver}
\usepackage{calligra}
\usepackage{amscd}
\usepackage{tikz}
\usepackage{mathrsfs}
\usepackage{enumerate}
\usepackage[colorlinks=true,linkcolor=blue,
            urlcolor=blue,
            citecolor=blue]{hyperref}
\usepackage{amsmath}
\numberwithin{equation}{section}

\newcommand{\Z}{\mathbb Z}
\newcommand{\Q}{\mathbb Q}

\newcommand{\C}{\mathbb C}
\newcommand{\N}{\mathcal N}
\renewcommand{\O}{\mathcal O} 

\newcommand{\F}{\mathbb F}
\newcommand{\Y}{\mathcal Y}
\newcommand{\E}{\mathcal E}

\newcommand{\dashr}{\dashrightarrow}
\newcommand{\Flbar}{\bar{\mathbb{F}}_\ell}

\newcommand{\Qpbar}{\overline{\mathbb{Q}}_p}
\newcommand{\Qlbar}{\overline{\mathbb{Q}}_\ell}
\newcommand{\p}{\mathfrak{p}}
\newcommand{\Dd}{\mathbb{D}}
\newcommand{\Dc}{\mathcal{D}}

\begingroup\lccode`~=`& \lowercase{\endgroup
	\newcommand{\spmat}[1]{%
		\left(
		\let~=&
		\begin{smallmatrix}#1\end{smallmatrix}
		\right)
}}
\DeclareMathOperator{\AffPerf}{AffPerf}

\DeclareMathOperator{\ind}{Ind}

\DeclareMathOperator{\ad}{ad}
\DeclareMathOperator{\BB}{BB}
\DeclareMathOperator{\id}{id}

\DeclareMathOperator{\lis}{lis}
\DeclareMathOperator{\pr}{pr}

\DeclareMathOperator{\Av}{Av}

\DeclareMathOperator{\Gc}{\mathcal{G}}

\DeclareMathOperator{\alg}{alg}

\DeclareMathOperator{\hck}{Hck}

\DeclareMathOperator{\ab}{ab}
\DeclareMathOperator{\pe}{\mathfrak{p}}
\DeclareMathOperator{\q}{\mathfrak{q}}

\DeclareMathOperator{\BL}{BL}

\DeclareMathOperator{\Spd}{Spd}
\DeclareMathOperator{\Sht}{Sht}
\DeclareMathOperator{\Sat}{Sat}

\DeclareMathOperator{\Spf}{Spf}

\DeclareMathOperator{\Cont}{Cont}
\DeclareMathOperator{\CT}{CT}

\DeclareMathOperator{\Heck}{Heck}
\DeclareMathOperator{\Div}{Div}

\DeclareMathOperator{\Isom}{Isom}

\DeclareMathOperator{\Aut}{Aut}

\DeclareMathOperator{\Hom}{Hom}

\DeclareMathOperator{\Bun}{Bun}
\DeclareMathOperator{\Rep}{Rep}
\DeclareMathOperator{\B}{B}

\DeclareMathOperator{\Spec}{Spec}
\DeclareMathOperator{\Bdr}{B_{dR}}
\DeclareMathOperator{\Bpdr}{B_{dR}^+}

\DeclareMathOperator{\Fc}{\mathcal{F}}

\DeclareMathOperator{\Perf}{Perf}

\DeclareMathOperator{\Spa}{Spa}
\DeclareMathOperator{\Gr}{Gr}

\DeclareMathOperator{\Gal}{Gal}

\DeclareMathOperator{\rel}{rel}

\newtheorem{thm}{Theorem}[section]
\newtheorem{prop}[thm]{Proposition}

\newtheorem{lem}[thm]{Lemma}
\newtheorem{cor}[thm]{Corollary}

\theoremstyle{definition}
\newtheorem{defn}[thm]{Definition}
\newtheorem{defprop}[thm]{Definition/Proposition}
\newtheorem{example}[thm]{Example}
\newtheorem{rmk}[thm]{Remark}

\renewenvironment{proof}{{\noindent \textit{\textbf{Proof.}}}\ }{\hfill $\square$\par}

\title{On some non-basic moduli spaces of p-adic Shtukas}

\author{Junwei Wu}
\date{}
\address{Academy of Mathematics and Systems Science, Chinese Academy of Sciences, No. 55, Zhongguancun East Road, Beijing 100190, China}\email{wujunwei@amss.ac.cn}
\begin{document}

\begin{abstract}
  For $[b], [b'] \in B(G)$, we study the non-empty Newton stratum  $\Gr_{G,\le \mu,b}^{[b']}$ in the $\Bpdr$-affine Grassmannian  under the Hodge-Newton decomposable condition. We show that this non-basic Newton stratum $\Gr_{G,\le \mu,b}^{[b']}$ is a parabolic induction. From this, we can show a Shtuka analogue of Boyer's trick.  As an application, we remove the minuscule  condition in \cite[Theorem 1.1]{Ham} and \cite[Theorem 4.13]{HI}.
\end{abstract}
\maketitle
\tableofcontents
\section{Introduction}

In this paper, we study the Newton strata of the Schubert variety in the  $\Bpdr$-affine Grassmannians $\Gr_{G,\le\mu}$ under the Hodge-Newton decomposable condition. Explicitly, for $[b], [b'] \in B(G)$ such that $\Gr_{G,\mu,b}^{[b']} \ne \emptyset$,  we show that the non-basic Newton stratum $\Gr_{G,\le \mu,b}^{[b']}$ is a parabolic induction  if the triple $(G,b',[\nu_{b}]-w_{0}\mu^{\diamond})$ is Hodge-Newton decomposable.

More precisely, we fix the following notation. Fix a prime number $p$. Let $F$ be a finite extension of $\Q_p$ with residue field $\F_q$, and let $\breve F$ denote the $p$-adic completion of the maximal unramified extension of $F$. Let $G$ be a connected reductive group over $F$, and let $\{\mu\}$ be a geometric conjugacy class of cocharacters
\[
\mu:\mathbb{G}_{m,\bar F}\to G_{\bar F}.
\]
Associated with the pair $(G,\{\mu\})$, we have the Schubert variety in the  $\Bpdr$-affine Grassmannians $\Gr_{G,\le \mu}$ which parametrizes $\Bpdr$-lattices with $G$-structure that are bounded by $\mu$ in the Bruhat order. Let $E$ be the reflex field of $\{\mu\}$. One of the main results of \cite{SW}  says that  $\Gr_{G,\le \mu}$ is a spatial diamond  over $\Spd \breve{E}$.

We now recall the construction of the Newton stratification on $\Gr_{G,\le \mu}$ following \cite[$\S$III.3]{FS}. Given $b\in G(\breve{F})$ and a perfectoid space $S$ over $k=\bar{\F}_q$, one can functorially construct a $G$-bundle $\E_b$ on the relative Fargues--Fontaine curve $X_{FF,S}$. By the Beauville--Laszlo lemma, $\Gr_{G,\le \mu}$ can be identified with the moduli space of modifications of the $G$-bundle $\E_b$:
\[
\Gr_{G,\le \mu}(S):=\{(\E,f)\mid f:\E_{b}\dashrightarrow \E,\ \rel(f)\le \mu\}/\simeq
\]
whose relative position is bounded by $\mu$. 
This gives rise to the Beauville--Laszlo uniformization map
\[
\BL_b:\Gr_{G,\le \mu}\to \Bun_G,\qquad (\E,f)\mapsto \E.
\]
Here $\Bun_G$ is the small $v$-stack of $G$-bundles on the Fargues--Fontaine curve, as in \cite[\S III]{FS}. By Fargues's main theorem in \cite{F}, there is a bijection
\[
|\Bun_G|\xrightarrow{\sim} B(G),
\]
where $B(G)$ denotes the set of $\sigma$-conjugacy classes in $G(\breve{F})$.

This map $\BL_{b}$ induces a Newton stratification on $\Gr_{G,\le \mu}$. For each $[b']\in B(G)$ in its image, we define the corresponding Newton stratum by
\[
\Gr_{G,\le \mu,b}^{[b']}:=\Gr_{G,\le \mu} \times_{\Bun_G} \Bun_G^{[b']},
\]
where $\Bun_G^{[b']}$ denotes the sub-$v$-stack of $\Bun_G$ consisting of those $G$-bundles that are fiberwise isomorphic to $\E_{b'}$. Moreover, the Newton stratum $\Gr_{G,\le \mu,b}^{[b']}$ is a locally closed, locally spatial subdiamond over $\Spd \breve{E}$.

We also recall the notion of Hodge--Newton
decomposability following \cite[Definition 3.1]{Ch}. For simplicity, we assume that $G$ is quasi-split in the introduction. We fix subgroups  $A\subset T \subset B$  of $G$ where $A$ is
a maximal split torus, $T$ is a maximal torus and $B$ is a Borel subgroup. We write $X_{*}(T)^+$ (resp. 
 $X_{*}(A)^+$ ) for the (resp. relative) dominant cocharacters. For $\delta \in X_{*}(A)_{\Q}^+$, we say a triple $(G,b,\delta)$ is Hodge-Newton decomposable if $[\nu_{b}]\le \delta $ and $\delta - [\nu_{b}] \in\langle\Phi^\vee_{0,M}\rangle_{\Q}$ for a proper Levi subgroup $M$ which contains the centralizer of $[\nu_{b}]$. In our situation, we assume that the triple
 $(G,b',\delta)$, where  $[b]\in B(G)$, $\delta=[\nu_{b}]-w_{0}\mu^{\diamond}$, is Hodge-Newton decomposable. We study the non-empty Newton stratum $\Gr_{G,\le \mu , b}^{[b']}$.

First, from the Hodge-Newton decomposable condition, we can find a proper standard Levi subgroup $M$ of $G$ and reductions $b_{M}$ and $b'_{M}$  of $b$ and  $b'$, respectively, such that $\nu_{b_M}$ and $\nu_{b'_M}$ are $G$-antidominant, $M$ contains the centralizer of $\nu_{b'_M}$ in $G$ and $\Gr_{M,\mu,b_{M}}^{[b'_{M}]} \ne \emptyset$(cf. Lemma \ref{lem-HN-decomp-HN-reducible}). Let $P=MB$ be a standard parabolic subgroup and $b_{P}, b'_{P} $ be the images of $b_{M}$ and $b'_{M}$ via the inclusion $M\subset P$. By Lemma \ref{lem-automorphism-P-bundle}, the $P$-reduction $\E_{b'_P}$ is the unique $P$-reduction of $\E_{b'}$ with Levi quotient isomorphic to $\E_{b'_M}$ and $\Aut(\E_{b'_P})=\Aut(\E_{b'})$. Let $\tilde{P}_{b}$ be the automorphism group of $\E_{b_P}$ and we write $P_b$ (resp. $G_b$) for the automorphism group of the $P$-isocrystal $b_P$(resp. $G$-isocrystal $b$). Then $P_{b}$ is a parabolic subgroup of $G_{b}$ over $F$.

We now state the main result in this paper.
\begin{thm}[{Proposition \ref{prop-para-induction-gra-quasi-split}, Corollary \ref{coro-HN-decomp-Grassmannian-general}}]\label{intr-thm-para-indu-gra-bound}
Assume that $G$ is quasi-split. Let $[b], [b']\in B(G)$ and set $\delta=[\nu_{b}]-w_{0}\mu^\diamond$. Suppose that $(G,b',\delta)$ is Hodge-Newton decomposable and $\Gr_{G,\mu,b}^{[b']}\ne \emptyset$. Then there exist a proper standard Levi subgroup $M$ of $G$ and reductions $b_{M}$ and $b'_{M}$  of $b$ and  $b'$, respectively, such that $\nu_{b'_M}$ and $\nu_{b_M}$ are $G$-antidominant, and $M$ contains the centralizer of $\nu_{b'_M}$ in $G$. For these choices, the natural injection $\Gr_{M, \le_{M} \mu,b_{M}}^{[b'_{M}]} \subset \Gr_{G,\le \mu,b}^{[b']}$ is a closed immersion. Moreover, its image is stable under $\tilde{P}_{b}$, and the action map induces a $\underline{G_{b}(F)}$-equivariant isomorphism:
\[\Gr_{M,\le_{M} \mu,b_{M}}^{[b'_{M}]} \times^{\underline{P_{b}(F)}}\underline{G_{b}(F)}\simeq \Gr_{G,\le \mu,b}^{[b']} . \]

\end{thm}

\begin{rmk}
  For a non quasi-split group $G$, we can  still show that $\Gr_{G,\le \mu,b}^{[b']}$ is a parabolic induction but we can not find a proper Levi subgroup $M$ of $G$ and reductions $b_{M}, b'_{M}$ of $b$ and $b'$, respectively, for which the proposition holds except in some special cases(cf. Example \ref{example-non-quasi-split}, Proposition \ref{prop-find-levi}). 
\end{rmk}

Our proof roughly follows the strategy of \cite{Han1}(or \cite{GI}).  Let $x\in \Gr_{G,\mu,b}^{[b']}(C)$ which corresponds to a modification of  $G$-bundles   $f_{x}\colon \E_{b} \dashrightarrow \E_{b'}$  of  type $\mu$ over $X$(here $X$ is the schematic Fargues-Fontaine curve associated to the algebraically closed perfectoid field $C$). By \cite[Lemma 2.4]{CFS}, the modification $f_{x}$ induces a bijection from
the set of $P$-reductions of $\E_{b}$ to the set of $P$-reductions of $\E_{b'}$ where $P$ is a parabolic
subgroup of $G$. Then the  $P$-reduction $\E_{b'_P}$ of $\E_{b'}$ induces a $P$-reduction $\E_{b,P}$ of $\E_{b}$ via $f_{x}$. By
Lemma \ref{lem-P-reduction-induby-modification-geopoint}(cf. \cite[Proposition 1.12]{CT}), we can compute the $P$-bundle $\E_{b,P}$. In fact, from Hodge-Newton decomposable condition(cf. Lemma \ref{lem-HN-decomp-HN-reducible}), we can show that  $\E_{b,P} \simeq \E_{b_P}$. Then from the moduli description of $\Gr_{P}$ and $\Gr_{G}$(cf. Proposition \ref{prop-moduli-descrip-Grassmannina}), there exists an isomorphism $g\in \Aut(\E_{b})$ and a modification of $P$-reductions $f_{P}:\E_{b_P} \dashrightarrow \E_{b'_P}$ such that $f_{P} \times^{P} G = f_{x}\circ g$. So from Proposition \ref{prop-pro-mv-intersection} and the structure of $\Aut(\E_b )$ and $\Aut(\E_{b_P})$(cf. Lemma \ref{lem-automorphism-P-bundle}), we can deduce an isomorphism:
\[\Gr_{G, \mu,b}^{[b']} \simeq \Gr_{M, \mu,b_{M}}^{[b'_{M}]} \times^{\underline{P_{b}(F)}}\underline{G_{b}(F)}.  \]

In the bounded case, the key observation is that, for $\mu' \le \mu$ such that $\Gr_{G,\mu',b}^{[b']}\ne \emptyset$, the triple $(G,b',\delta') $ with $\delta'=[\nu_{b}]-w_{0}\mu'^{\diamond} $ is also Hodge-Newton decomposable for the same Levi subgroup $M$, then we can deduce that
\[\Gr_{G, \le \mu,b}^{[b']} \simeq \Gr_{M, \le_{M} \mu,b_{M}}^{[b'_{M}]} \times^{\underline{P_{b}(F)}}\underline{G_{b}(F)}.  \]

From this proposition, we can prove a generalization of Boyer’s trick for some moduli of $p$-adic Shtukas. For $[b],[b']\in B(G)$, we recall that $\Sht(G,b,b',\mu)_\infty$ is the moduli space of $p$-adic Shtukas over $\Spd \breve{E}$ which parametrizes the modifications:
\[  \E_{b}\dashrightarrow \E_{b'} \]of $G$-bundles on the Fargues-Fontaine curve $X$  with meromorphy condition bounded by $\mu$. We write $\mathring{\Sht}(G,b,b',\mu)_{\infty}$ for the open subspace of $\Sht(G,b,b',\mu)_\infty$ whose meromorphy condition is exact $\mu$. If $[b']=1$, we also use the notation $\Sht(G,b,\mu)_{\infty}$ for $\Sht(G,b,1,\mu)_{\infty}$. By \cite[$\S$23]{SW}(or \cite[$\S$2]{Ima}),  $\Sht(G,b,b',\mu)_\infty$ is a locally spatial diamond over $\Spd \breve{E}$.

Now we state some applications of the results above.
 In \cite{GI}, Gaisin and Imai show that $\mathring{\Sht}(G,b,b',\mu)_{\infty}$ is a parabolic induction under
the Hodge–Newton reducibility condition, by combining Hansen’s results \cite{Han1} on canonical filtrations with Tannakian formalisms. We give an alternative proof that follows the same overall strategy but works directly, without using filtered fiber functors to reduce to the case of $\mathrm{GL}_n$. And from Theorem \ref{intr-thm-para-indu-gra-bound} above, we can show $\Sht(G,b,b',\mu)_\infty$ is itself a parabolic induction under Hodge-Newton decomposable condition. Let $R\Gamma_{c}(G,b,b',\mu)$ be the cohomology of moduli of local Shtukas $\Sht(G,b,b',\mu)_{\infty}$ from \cite{Ima}. 

For a smooth representation $\rho$ of $G_{b'}(F)$,
we put
\[
R\Gamma_c(G,b,b',\mu)[\rho]
:=
R\Gamma_c(G,b,b',\mu)
\otimes^{\mathbb L}_{\mathcal H(G_{b'}(F))}\rho
\]
and
\[
R\Gamma_c^{\flat}(G,b,b',\mu)[\rho]
:=
R\mathrm{Hom}_{G_{b'}(F)}
(R\Gamma_c(G,b,b',\mu),\rho)^{\mathrm{sm}},
\]
where $\mathcal H(G_{b'}(F))$ denotes the smooth
Hecke algebra of $G_{b'}(F)$. Combining this result with some results from \cite[Proposition 4.11]{HI}, we obtain a
generalization of the Harris-Viehmann conjecture
\cite[Conjecture 8.5]{RV} for general $\mu$ under the Hodge–Newton decomposable condition.

\begin{thm}[{Theorem \ref{thm-harris-vie-conj-hodge-newton}}]\label{thm-harris-vie}
Assume that $G$ is quasi-split. Let $[b],[b']\in B(G)$ with $[b]$ basic, and set $\delta=[\nu_b]-w_0\mu^\diamond$.
Suppose that $(G,b',\delta)$ is Hodge-Newton decomposable and $\Gr_{G,\mu,b}^{[b']}\ne \emptyset$. We use the notations in Theorem \ref{intr-thm-para-indu-gra-bound}. Let $\rho$ be a smooth representation of $G_{b'}(F)$ which can be also seen as a smooth representation of $M_{b'_M}(F)$ via the canonical isomorphism $G_{b'} \cong M_{b'_M}$. 
We have isomorphisms
\begin{align*}
R\Gamma_{c} (G,b,b',\mu)[\rho] & \cong 
\ind_{P_{b}(F)}^{G_{b}(F)} R\Gamma_{c} (M,b_{M},b'_{M},\mu)[\rho\otimes\delta_{P,b'_M}] \otimes\|\cdot\|^{d/2}[-d],\\
R\Gamma_{c}^{\flat}(G,b,b',\mu)[\rho] & \cong 
\ind_{P_{b}(F)}^{G_{b}(F)} R\Gamma_{c}^{\flat} (M,b_{M},b'_{M},\mu)[\rho]
\otimes\|\cdot\|^{d/2}[d]
\end{align*}
in the derived category of $G_{b}(F)\times W_{E}$-representations, where $G_{b}(F)$ acts smoothly and $W_{E}$ acts continuously. Here $d=\langle 2\rho_{G}-2\rho_{M},\mu\rangle$, $\delta_{P,b'_M}$ is the character of $M_{b'_M}(F)$
defined in \cite[$\S$3.1(3)]{HI} and $\|\cdot\|$ denotes the norm character of $W_E$ under the geometric normalization of local class field theory.
\end{thm}
\begin{rmk}
  For simplicity, we have stated Theorem \ref{thm-harris-vie} only in
the case where $[b]$ is basic. The general case is
treated in Theorem \ref{thm-harris-vie-conj-hodge-newton}. In particular, the second isomorphism removes the
minuscule assumption in \cite[Theorem 4.13]{HI},
whose proof relies on \cite[Theorem 4.26]{GI}.
\end{rmk}
 
 Now we discuss two further applications. 

\noindent \textit{Supercuspidal part of the cohomology of some $p$-adic period domains} 

Assume in this paragraph that $\mu$ is minuscule, that $[b]\in B(G,\mu)$ is
basic, and that $B(G,\mu)$ is fully Hodge--Newton decomposable.
The local Shtuka space $\Sht(G,b,\mu)_{\infty} \simeq \mathcal{M}(G,b,\mu)_{\infty}^{\diamond}$ is diamond version of the local Shimura variety with infinite level structure. Consider the Grothendieck-Messing period map
\[\pi_{GM}: \mathcal{M}(G,b,\mu)_{\infty}^{\diamond} \to \Fc(G,\mu,b)^{a,\diamond}  \]which  is a pro-\'etale $G(F)$-torsor. Let $\pi$ be a smooth representation of $G(F)$ over $\Qlbar$. By descent along $\pi_{GM}$, we
construct a $G_b(F)$-equivariant $v$-sheaf $\Gc_\pi$ on
$\Fc(G,\mu,b)^{a,\diamond}$. Moreover,
\[
   \Gc_\pi\in
   D_{\blacksquare}\bigl(\Fc(G,\mu,b)^{a,\diamond},\Qlbar\bigr)
\]
is a solid $\Qlbar$-sheaf.

Let $\C_p$ be the $p$-adic completion of $\Qpbar$. Recall that if $
   f:X\to \Spd(\C_p)$ is a cohomologically smooth morphism of diamonds and
$ \Fc\in D_{\blacksquare}(X,\Qlbar)$,
then one can define compactly supported cohomology
\[
   R\Gamma_c(X,\Fc)
\]
using the functor $f_\natural$ constructed in \cite[VII.3.1]{FS}(cf. \cite[Introduction]{GI}). Also we consider the $v$-cohomology
\[ R\Gamma (X, \Fc)  \]using the $v$-pushforward $f_{v*}$ and $R\Gamma(X, \Fc) =f_{\blacksquare,*} \Fc $ by \cite[Proposition VII.2.1]{FS}.

Let $\Fc(G,\mu,b)^{a}_{\C_p}$ be the base change of $\Fc(G,\mu,b)^{a}$ to $\C_{p}$. The complex $ R\Gamma_{c}(\Fc(G,\mu,b)^{a,\diamond}_{\C_p},\Gc_{\pi} )$ is a complex of smooth $G_{b}(F)$-representations, while $R\Gamma(\Fc(G,\mu,b)^{a,\diamond}_{\C_{p},v},\Gc_{\pi} ) $ is a complex of solid $G_{b}(F)$-representations. After taking the smooth vectors of  $R\Gamma(\Fc(G,\mu,b)^{a,\diamond}_{v},\Gc_{\pi} ) $, we can deduce that the supercuspidal parts of the two cohomology complexes coincide which was conjectured by Chen-Fargues-Shen(cf. \cite[Conjecture 7.3]{CFS}).

\begin{thm}
[{Theorem \ref{CFS-conj}}]
Let $\mu$ be minuscule. Assume that $B(G,\mu)$ is fully Hodge--Newton
decomposable, and let $[b]\in B(G,\mu)$ be basic. Then the natural map
\[
   R\Gamma_c
   \bigl(
      \Fc(G,\mu,b)^{a,\diamond}_{\C_p},
      \Gc_\pi
   \bigr)_{\mathrm{cusp}}
   \to
   R\Gamma
   \bigl(
      \Fc(G,\mu,b)^{a,\diamond}_{\C_p,v},
      \Gc_\pi
   \bigr)^{\mathrm{sm}}_{\mathrm{cusp}}
\]
is an isomorphism in the derived category of smooth
$G_b(F)$-representations with $\Qlbar$-coefficients. Here
$(-)_{\mathrm{cusp}}$ denotes the supercuspidal part.
\end{thm}

\noindent \textit{Zelevinsky duality on some basic local Shtuka spaces}

Another application of Theorem \ref{intr-thm-para-indu-gra-bound} is that we can remove the minuscule assumption in \cite[Theorem 1.1]{Ham}. Let $G$ be a reductive group over $F$, and let $\Dd_{G}$ denote the Zelevinsky involution functor on $D(G(F),\Qlbar)$. This functor restricts to an equivalence on the subcategory of compact objects. We refer the readers to \cite[Introduction]{Ham} for a detailed overview.

For $[b']=1$, we use the notation $R\Gamma_{c}(G,b,\mu) $ for the cohomology of moduli of local Shtukas $R\Gamma_{c}(G,b,1,\mu)$. For $\pi$  (resp. $\rho$) a supercuspidal representation of $G(F)$ (resp. $G_{b}(F)$),  we consider the complexes
$ \Dd_{G_b}(R\Gamma_{c}(G,b,\mu)[\pi])  $ and $\Dd_{G}(R\Gamma_{c}(G,b,\mu)[\rho])$. There should exist isomorphisms
\[ \Dd_{G_b}(R\Gamma_{c}(G,b,\mu)[\pi])=R\Gamma_{c}(G,b,\mu)[\Dd_{G}(\pi)] \]and \[\Dd_{G}(R\Gamma_{c}(G,b,\mu)[\rho])=R\Gamma_{c}(G,b,\mu)[\Dd_{G_b}(\rho)].\]
These isomorphisms were proved in
\cite[Theorem 1.1]{Ham} under the fully Hodge--Newton decomposable condition,
with the additional assumption that $\mu$ is minuscule. Hamann conjectured in
\cite[Remark 1.1]{Ham} that the minuscule assumption should be unnecessary. We
confirm this expectation using Theorem \ref{thm-harris-vie}.

\begin{cor}[{Proposition \ref{prop-BZ-duality}}]
    For a basic local Shtuka datum $(G,b,\mu)$ such that the Kottwitz set $B(G,\mu)$ is fully Hodge-Newton decomposable and $\pi$(resp. $\rho$) a supercuspidal representation of $G(F)$(resp. $G_{b}(F)$), we have isomorphisms:
    \[ \Dd_{G_b}(R\Gamma_{c}(G,b,\mu)[\pi])=R\Gamma_{c}(G,b,\mu)[\Dd_{G}(\pi)] \]and \[\Dd_{G}(R\Gamma_{c}(G,b,\mu)[\rho])=R\Gamma_{c}(G,b,\mu)[\Dd_{G_b}(\rho)]\]as complexes of $G_{b}(F)\times W_{E}$ and $G(F) \times W_{E}$-modules, respectively.
\end{cor}

We briefly describe the organization of this article. In $\S$\ref{sec-isocrystal-bundle}, we review the theory of $H$-isocrystals and $H$-bundles on the Fargues-Fontaine curve for a connected linear algebraic group $H$. In $\S$\ref{sec-bdr-affinegrassmannian}, we review the structure of $\Bpdr$-affine Grassmannian $\Gr_{H}$ for a connected linear algebraic group $H$, focusing on reductive groups and their parabolic subgroups. In $\S$\ref{sec:Para}, we review the Hodge-Newton decomposable condition and show that the non-basic Newton strata in the $\Bpdr$-affine Grassmannian (resp. local Shtuka space) are parabolic induction under Hodge-Newton decomposition condition. As an application, in $\S$\ref{sec:App}, we get some cohomological consequences. 
\section*{Notations}
We use the following notations:
\begin{itemize}
\item $F$ is a finite degree extension of $\Q_p$ with residue field $\F_q$ and $\pi \in O_F$ is a uniformizer.
\item $\bar F $ is an algebraic closure of $F$ and $\Gamma = \Gal (\bar F)$.
\item $\breve{F} =\widehat{F^{un}}$ is the completion of the maximal unramified extension of $F$ with Frobenius.
\item $C= \widehat{\bar{F}}$ is the completion of the algebraic closure of $F$. Let $k$ be the algebraic closure of $\F_q$. 

\item Let $G$ be a connected reductive group over $F$, and let $G^*$ be a quasi-split inner form of $G$ equipped with an inner twisting $\psi: G_{\breve{F}} \xrightarrow{\sim} G^*_{\breve{F}}$.

\item Let $H$ be a  connected linear algebraic group over $F$

\item $\Perf_k$ is the category of perfectoid spaces over $k$, $\Perf'_k$ is the category of perfectoid Tate $k$-algebras and 
$\AffPerf_k$ is the category of affinoid perfectoid spaces over $k$.
For $S \in \Perf_k$, let $\Perf_S$ denote the category of perfectoid spaces over $S$. 

\item For $S \in \Perf_k$, we write $X_{S}$ for the associated relative adic Fargues--Fontaine curve. 
For $S \in \AffPerf_k$, we write $X_{S}^{\alg}$ for the associated schematic Fargues--Fontaine curve. 
We simply write $X$ for $X_{C^{\flat}}$, where $C^{\flat}$ is the tilt of $C$.

\item $A\subset T \subset B$ are a maximal split torus, $T=C_{G^*} (A)$ a minimal Levi and $B$ a Borel subgroup in $G^*$. We reserve the notation $T$ for a maximal torus in $G$.
\item $(X^* (T),\Delta, X_*(T), \Check{\Delta} )$ is the absolute root datum with positive roots $\Phi^+$ and simple roots $\Delta $ with respect to the choice of $B$.
\item $(X^*(A), \Phi_0,  X_*(A),\Pi_0)$ is the relative root datum with positive roots $\Delta^+_0$ and simple (reduced) roots $\Delta_0$.
\item If $M$ is a standard Levi subgroup in $G^*$ we note by a subscript $M$, for example $\Delta_M$,
 the corresponding roots or coroots showing up in $\text{Lie} (M)$. For example $M\mapsto \Delta_{0, M}$ induces a bijection between the standard Levi subgroups and subsets of $\Delta_0$.
 \item If $\Dd$ is the slope pro-torus with characters $X^* (\Dd)=\Q$,
 we set 
  \begin{align*}
     \N (G^*)& = \big [ \Hom (\Dd_{\overline{F}},G^{*}_{\overline{F}}) \, /\, G^{*}(\overline{F})\text{-conjugacy}\big ]^\Gamma  \\
     &=(X_{*}(T)_{\Q}^+)^{\Gamma}
 \end{align*}
 the Newton chamber. Via the inner twisting between $G$ and $G^*$, there is an identification 
 $$
 \N(G)=\N (G^*)=X_{*} (A)_\Q^+.
 $$
 This is equipped with the usual order $\nu_1\leq \nu_2$ if and only if $\nu_2-\nu_1 \in \Q_{\geq 0}\Phi_0^{+,\vee}$.
 \item $\pi_{1}(G^*)$ is the algebraic fundamental group of $G^*$, and $\pi_1(G^*)_\Gamma$ is its Galois coinvariant. Via the inner twisting between $G$ and $G^*$, there are identifications
 \[\pi_1(G)=\pi_1(G^*),\quad \pi_1(G)_\Gamma=\pi_1(G^*)_\Gamma.\] 
 \item $G_{\ad}$ is the adjoint group associated to $G$ and $G_{\mathrm{der}}$ is the derived subgroup of $G$.
 
\item We let $* = \Spd(k)$.

 \item We let $\hat{G}$ denote the Langlands dual group of $G$ with fixed splitting $(\hat{T}, \hat{B}, \{X_\alpha\})$.

\item Unless otherwise stated, the term ``category'' refers to
an $(\infty,1)$-category. All functors are implicitly derived.
We write $\Dc(-)$ for a derived $\infty$-category and
$D(-)$ for its homotopy category.

\item For a connected reductive group $G$ over $F$, we
write $D(G(F),\Lambda)$ for the unbounded (left-completed)
derived category of smooth representations of $G(F)$ on
$\Lambda$-modules. We regard a smooth representation as a
complex concentrated in degree zero.

\end{itemize}

\section{\texorpdfstring{$H$}{}-isocrystals and \texorpdfstring{$H$}{}-bundles on the Fargues-Fontaine curve}\label{sec-isocrystal-bundle}

\subsection{\texorpdfstring{$H$}{}-isocrystals}
 Let $H$ be a smooth connected linear algebraic group over $F$. We write $B(H)$ for the $\sigma$-conjugacy classes in $H(\breve{F})$. In this subsection, we review some properties of  $H$-isocrystals and  $B(H)$ following \cite{Kot1},\cite{Kot2}, \cite{HK}.
 Fix a Levi decomposition $H=U\rtimes M$, where $U=R_{u}H$ and $M$ is the reductive quotient. We write $p\colon H\to M$ for the reductive quotient and fix a section $i: M\to H$.

For $b\in H(\breve{F})$, we can define an $H$-isocrystal $b$ which is an exact $\otimes$-functor 
\[ b: \Rep_{H}(F) \to \mathrm{Isoc}: (V,\rho) \mapsto (V_{\breve{F}}, \rho(b)\sigma).  \]
For $b,b'\in H(\breve{F})$, any isomorphism $b\simeq b'$ of $H$-isocrystals is given by an element $g\in H(\breve{F})$ such that $b'=gb\sigma(g)^{-1}$, in which case we say that $b,b'$ are $\sigma$-conjugate. Let $B(H) $ be the $\sigma$-conjugacy classes of $H(\breve{F})$. Then $B(H)$ is identified with the set of isomorphism classes of $H$-isocrystals. 

 For any $b\in H(\breve F)$, the Dieudonné–Manin theory of isocrystals gives a homomorphism $\nu_b\colon\Dd_{\breve F}\to H_{\breve F}$. Its geometric conjugacy class is $\Gamma$-invariant and depends only
on the $\sigma$-conjugacy class $[b]$. We call
\[
  [\nu_b]\in
  \bigl(\operatorname{Hom}_{\bar F}(\mathbb D_{\bar F},H_{\bar F})
        /H(\bar F)\bigr)^{\Gamma}
\]
the \emph{Newton point} of $[b]$. The projection $p$ induces a
bijection $B(H)\simeq B(M)$ by \cite{Kot2}. Let $b_M=p(b)$. We have
\[
  \nu_{b_M}=p\circ\nu_b,\qquad [\nu_b]=[i\circ\nu_{b_M}].
\]
We call $b$ \emph{basic} if $\nu_b$ factors through $Z(H)_{\breve F}$ and we write $B(H)_{\mathrm{basic}}$ for the subset of basic $\sigma$-conjugacy classes in $B(H)$. From \cite[$\S$4.1]{HK}, $b$ is basic in $H$ if and only if $b_M$ is basic in $M$ and the adjoint action of $\nu_{b_M}$ on $\mathrm{Lie}(U)$ has weight $0$. Moreover, $B(H)_{\mathrm{basic}}\subseteq B(M)_{\mathrm{basic}}$,
and the inclusion can be strict (cf. \cite[Example 2.2.1]{HK2}).

Also we can define the Kottwitz invariant
    \[ \kappa_{H}\colon B(H) \simeq B(M) \stackrel{\kappa_{M}}{\longrightarrow} \pi_{1}(M)_{\Gamma}.\]
For $b\in H(\breve{F})$, we define the automorphism group $H_{b}$ of the $H$-isocrystal $b$ by sending an $F$-algebra $R$ to the automorphism group
\[
  H_b(R)=\{g\in H(R\otimes_F\breve F)\mid gb=b\sigma(g)\}.
\]
It is a connected linear algebraic group over $F$. If $b' =gb\sigma(g)^{-1} $, we have a canonical isomorphism $H_{b}\simeq H_{b'}$ by conjugation. If $[b]$ is basic, $H_b$ is an inner form of $H$.

 \subsection{Kottwitz set for reductive groups}If $H=G$ is reductive, we recall some basic properties of $B(G)$  from \cite{Kot1} and \cite{Kot2}.

\begin{prop}[{\cite{Kot1}, \cite{Kot2}}]
    Let $G$ be a connected reductive group over $F$. The following assertions hold.
\begin{enumerate}
\item For $b\in G(\breve{F})$, $G_b $ is an inner form of a Levi group $M$ of $G^*$ which is the centralizer of $[\nu_b]$ in $G^{*}$.
    \item The restriction of $\kappa_{G} $ to $B(G)_{basic}$
     induces a bijection:
     \[ B(G)_{basic} \simeq \pi_{1}(G)_\Gamma . \]
     Moreover, if $[b]\in B(G)_{basic}$ and $\mu\in X_*(T)^+$ satisfies $\kappa_{G}([b])=\mu^{\sharp} \in \pi_{1}(G)_\Gamma$, then $[\nu_b]=\Av_{\Gamma}\Av_{W}(\mu)$ where $\Av_W$ (resp. $\Av_\Gamma$)denotes the $W$-average(resp. $\Gamma$-average).
     \item The map $(\nu,\kappa_{G}): \B(G) \to  \N(G)\times \pi_{1}(G)_\Gamma$ is injective.
     \item The Kottwitz set $B(G)$ is equipped with a partial order defined by $[b_1] \le [b_2]$ if and only if $[\nu_{b_1}] \le [\nu_{b_2}]$ and $\kappa_{G}(b_1)=\kappa_{G}(b_2)$.
     \end{enumerate}
    
\end{prop}

Let $\mu \in X_{*}(T)^+$. Recall the Kottwitz set (cf. \cite[$\S$6]{Kot2})
\[   B(G,\mu):=\{[b]\in B(G)| [\nu_{b}] \le \mu^{\diamond}, \kappa([b])=\mu^{\sharp} \}.  \]
and \[ A(G,\mu):=\{ [b]\in B(G)| [\nu_{b}] \le \mu^{\diamond}\}.\]
Both of them are finite sets in $B(G)$, where 
\[\mu^{\diamond}=\frac{1}{[\Gamma:\Gamma_{\mu}]} \sum_{\gamma\in \Gamma/\Gamma_{\mu}} \gamma \mu \]here $\Gamma_\mu$ denotes the stabilizer of $\mu$ for $\Gamma$-action, and $\mu^{\sharp}$ is the image of $\mu$ via the quotient map $X_{*}(T) \to \pi_{1}(G)_{\Gamma}$.

And we also need the generalized Kottwitz set defined in \cite[$\S$4]{CFS}:
\begin{defn}[\cite{CFS}, Definition 4.1]
    For $\varepsilon \in \pi_{1}(G)_{\Gamma}$ and $\delta \in X_{*}(A)_{\Q}^+$, we set 
    \[  B(G,\varepsilon,\delta):=\{[b]\in B(G)|\, \kappa_{G}([b])=\varepsilon, [\nu_{b}] \le \delta \}  \]
\end{defn}
By definition, $B(G,\mu)=B(G,\mu^{\sharp}, \mu^{\diamond})$. And we have a partial order on $B(G,\varepsilon,\delta)$ which comes from the partial order on $B(G)$.

\subsection{ \texorpdfstring{$H$}{}-bundles on the Fargues-Fontaine curve}
In this subsection, we review the structure of $\Bun_{H}$ for a connected linear algebraic group over $F$ following \cite{FS} and \cite{Ham2}. Let $H$ be a smooth connected linear algebraic group over $F$. For $S=\Spa(R,R^{+})\in\AffPerf_k$, we write
$S\mathbin{\dot{\times}}\Spa \mathcal O_F$
for the analytic adic space defined in \cite[$\S$11.2]{SW}. Let $\phi_S$ be the automorphism induced by the $q$-power
Frobenius on $S$, and set
$\Y_{(0,\infty)}(S)\colon=(S\mathbin{\dot{\times}}\Spa \mathcal O_F)
\setminus\{\pi=0\}$.
The \emph{relative adic Fargues--Fontaine curve} is
\[
X_S:=\Y_{(0,\infty)}(S)/\phi_S^{\mathbb Z}.
\]
Take a topologically nilpotent unit $\varpi_R$ in $R$, we define a continuous map
\[
  \kappa_S : \Y_{(0,\infty)}(S) \longrightarrow (0,\infty)
\]
by
\[
  \kappa_S(x)
  = \frac{\log \lvert[\varpi_R]\rvert_{\tilde{x}}}
         {\log \lvert \pi \rvert_{\tilde{x}}}
\]
where $\tilde{x}$ is the maximal generalization of
$x\in\Y_{(0,\infty)}(S)$ and $\lvert\cdot\rvert_{\tilde{x}}$
denotes the valuation corresponding to $\tilde{x}$.
For an interval $I$ in $(0,\infty)$, let $\Y_I(S)\colon =\kappa_S^{-1}(I)$ and $B_{I}(S)=\O(\Y_I(S))$.

We also have the \emph{relative schematic Fargues-Fontaine curve} $X_S^{\alg}$ defined as 
\[
X_S^{\alg}:=\mathrm{Proj}\left( \bigoplus_{d=0}^{\infty} B_{(0,\infty)}(S)^{\phi_S=\pi^d}\right).
\]
When $S=\mathrm{Spa}(C,C^+)$ with $C$ an algebraically closed perfectoid field, we write $X$ for $X_{S}^{\alg}$. 

By GAGA, we have a  tensor exact equivalence:
\[ \Bun(X_S) \simeq \Bun(X_{S}^{\alg}). \] 
Each $b\in H(\breve F)$ defines an $H$-bundle $\E_b$ on $X_S$
by descending the trivial bundle on $\Y_{(0,\infty)}(S)$ under
$b\sigma\times\phi_S$. By GAGA, this is equivalent to an exact tensor functor:
\[ \Rep_{F}(H) \to \Bun(X_S)\simeq \Bun(X_{S}^{\alg}): (\rho, V) \mapsto \bigoplus_{d\in \mathbb Z} \left(V_{\breve{F}} \otimes_{\breve{F}}B_{(0,\infty)}(S)\right)^{\rho(b)\phi_S=\pi^d}.  \]And its isomorphism class depends only on the $\sigma$-conjugacy class of $b$. We write $\Bun_{H}$ for the prestack which sends $S\in \Perf_k $ to the groupoid of $H$-bundles over $X_S$. By \cite[Proposition 19.5.3]{SW} and \cite[Proposition III.1.3]{FS}, $\Bun_H$ is a small $v$-stack. Then  we get a map
$\B(H) \to | \Bun_{H} | $. 
For $[b]\in B(H)$, let $\tilde{H}_b $ be the $v$-sheaf on $\Perf_k$ sending $S\in \Perf_k$ to the automorphism group $\tilde{H}_b (S)=\underline{\mathrm{Aut}}_{X_S}(\E_b)$ and  $\Bun_{H}^{[b]}$ be the sub-$v$-stack of $\Bun_H$:
\[\Bun_{H}^{[b]}:= \Bun_H \times_{|\Bun_H |} \{[b] \}.\]
Let $[b_M] \in B(M)$ be the image of $[b]$. We also denote:
\[ \Bun_{H}^{[b_M]}:= \Bun_{H} \times_{\Bun_M} \Bun_{M}^{[b_M]}.    \]

\begin{prop}\label{prop-properties-Bun_H}

\begin{enumerate}
    \item $\Bun_{H}$ is an $\ell$-cohomologically smooth Artin $v$-stack and the morphism $\p\colon \Bun_{H} \to \Bun_{M}$ is an $\ell$-cohomologically smooth morphism.

    \item Let $b\in H(\breve{F})$ be basic.  We have an isomorphism
\[
  \Bun_{H}
  \xrightarrow{\sim}
  \Bun_{H_b},
  \qquad
  \E \longmapsto
  \underline{\mathrm{Isom}}(\E_{b}, \mathcal{E})
\]
of $v$-stacks.
    \item Let $[b]\in B(H)$. Then $\Bun_{H}^{[b]} \subset \Bun_{H}$ is a locally closed $v$-substack. Moreover, we have an isomorphism of small $v$-stacks:
\[\Bun_{H}^{[b]}\simeq [*/\tilde{H}_{b}].\]
If $[b] \in B(H)$ is basic, then $\Bun_{H}^{[b]}\subset \Bun_{H}$ is open and $\tilde{H}_{b}=\underline{H_{b}(F)}$.
\end{enumerate}

\end{prop}
\begin{proof}
\begin{enumerate}
    \item We follow the same strategy as in the case where $H$ is a parabolic subgroup. In that case, the first statement follows from \cite[Proposition 4.8]{Ham2} and the second statement follows from \cite[Proposition 3.18]{Ham2}. We omit the details.
    \item  It follows from \cite[Theorem 4.2]{HK}.
    \item When $H=M$ is reductive, this follows from \cite[Theorem III.0.2]{FS}. When $H$ is not reductive, let $[b_{M}]\in B(M) $ be the image of $[b]$. Then $\Bun_{H}^{[b_M]}\subset \Bun_{H} $ is a locally closed $v$-substack since $\p$ is open. We claim that $\Bun_{H}^{[b]} \subset \Bun_{H}^{[b_{M}]}$ is a closed immersion. As closed immersion can be checked $v$-locally, we may take $S\in\AffPerf_{k}$ such that an $S$-point of $\Bun_{H}^{[b_{M}]}$ corresponds to an $H$-torsor $\E$ on $X_{S}^{\alg}$ such that  $\E \times^{H} M \simeq \E_{b_M}$. Let $S' \to S $ be the pullback of $S\to \Bun_{H}^{[b_M]}$ under the inclusion $\Bun_{H}^{[b]} \to \Bun_{H}^{[b_M]}$. Then we need to prove $S' \to S$ is a closed immersion. Consider the pro-\'etale sheafification of the presheaf:
    \[ \Fc: S'\to S \in \AffPerf_{k/S} \mapsto H^{1}(X_{S'}^{\alg}, \mathcal{U})   \]where $\mathcal{U}=\E_{b}\times^{H, \mathrm{ad}} U$. As $U$ admits  the filtration by commutator subgroups (cf. \cite[Lemma 3.7]{HI}), we can reduce inductively to the case when $\mathcal{U}$ is a semistable vector bundle of slope $\lambda$. When $\lambda\ge 0$, $\Fc$ vanishes. When $\lambda <0$,  $\Fc$ is a partially proper locally spatial diamond by \cite[Proposition II.2.5]{FS}. Let $0: S\to \Fc$ be the zero section which is a closed immersion since $\Fc \to S$ is separated. Moreover, we have a Cartesian diagram: 
    \[
\begin{tikzcd}
  S' \arrow[r] \arrow[d] & S \arrow[d, "\E"] \\
  S \arrow[r, "0"]                & \Fc
\end{tikzcd}
\]which implies $S' \to S$ is a closed immersion and hence
     $\Bun_{H}^{[b]} \subset \Bun_{H}$ is a locally closed sub-$v$-stack. For the second statement, from the discussion above, we know $*\to \Bun_{H}^{[b]}$ is a $v$-cover and $*\times_{ \Bun_{H}^{[b]}}* \simeq \tilde{H}_{b}$ and then we get the desired isomorphism.
If $[b]$ is basic, $\Bun_{H}^{[b]}\simeq \Bun_{H}^{[b_{M}]}$ , and hence $\Bun_{H}^{[b]} \subset \Bun_{H}$ is open. When $[b]\in B(H)$ is basic, we have $\tilde{H}_{b}=\underline{H_{b}(F)}$ from the same proof in \cite[Proposition III.4.2]{FS}.

\end{enumerate}

\end{proof}

\begin{rmk}
The fiber of  $\Bun_{H}^{[b_{M}]} \to \Bun_{M}^{[b_M]}$ over $*\to \Bun_{M}^{[b_M]}$ is an iterated fibration of the absolute Picard $v$-groupoids (cf.\cite[Lemma 3.7]{HI}). There is a stratification on $\Bun_{H}$ with cohomological strata 
$\Bun_{H}^{[b_{M}]}$ induced from the Newton stratification on $\Bun_{M}$ since the morphism $\p\colon \Bun_{H} \to \Bun_{M}$ is open. 
\end{rmk}

\subsection{Reduction of \texorpdfstring{$G$}{}-bundles and Kottwitz set for reductive groups}

In this section, we recall the reduction of $G$-bundles and Kottwitz set $B(G)$ from \cite{F} and \cite{CFS}. 

\begin{defn}[{\cite[Definition 2.1]{Ch}}]
\begin{enumerate}
    \item Let $G' \subseteq G$ be a closed subgroup of $G$.
    Suppose $\E$ is a $G$-bundle on $X$.
    A reduction of $\E$ to $G'$ is a pair
    $(\E_{G'},\iota)$, where $\E_{G'}$ is a $G'$-bundle
    and $\iota \colon \E_{G'}\times^{G'} G
    \xrightarrow{\sim} \E$ is an isomorphism of $G$-bundles.
    We will also write $\E_{G'}$ for such a reduction if we do not need to emphasize $\iota$.

    \item Two reductions $(\E_{G'},\iota)$ and
    $(\E'_{G'},\iota')$ of $\mathcal{E}$ to $G'$ are called
    equivalent if there exists an isomorphism
    $u \colon \E_{G'} \xrightarrow{\sim} \E'_{G'}$
    such that $\iota = \iota' \circ (u \times^{G'} G)$.  We sometimes write a reduction $(\E_{G'},\iota)$ for the equivalence class of reductions $(\E_{G'},\iota)$. 
\end{enumerate}
\end{defn}

In this subsection, we assume $G$ is quasi-split. 

\subsubsection{Parabolic reduction}
\begin{defn}[{\cite[Remark 3.7]{NV}}]\label{defn-slope-vector}
    Let $P$ be a parabolic subgroup with its Levi quotient $M$, $\E$ be a G-bundle on $X$ and $\E_P$ a reduction to $P$. Then we define the slope vector $v(\E_{P})$ of $\E_P$ by the map: 
    \[  X^{*}(P)\to \Z, \,\,  \chi \mapsto \deg \chi_{*} \E_{P}  \]
    which is Galois invariant and hence can be seen as an element of $X_{*}(A)_{\Q} $ since we have the inclusion 
    \[  \Hom_{\Z} (X^{*}(P), \Z)^{\Gamma}=X_{*} (M^{ab})^{\Gamma} \subset X_{*}(A_{M})_\Q \subset X_{*} (A)_{Q}      \]
    where $M^{ab}$ is the cocenter of $M$ and $A_{M} \subset A $ is the maximal split central torus of $M$.
\end{defn}
\begin{defn}
    Let $\E$ be a $G$-bundle on $X$. It is called semi-stable if for any standard parabolic subgroup $P$ of $G$, any reduction $\E_P$ of $\E$ to P, and any $\chi \in X^{*}(P/Z_{G})^{+}$, we have $\deg \chi_{*} \E_{P} \le 0$. Here $(\,)^+$ is with respect to the roots in $\mathrm{Lie}   U$ where $U$ is the unipotent radical of $P$. 
\end{defn}

By \cite[Theorem 1.7]{CFS}, for any $G$-bundle $\mathcal{E}$ on $X$, there exists a unique standard parabolic subgroup $P$ of $G$ and a unique reduction $\mathcal{E}_P$ to $P$, called the \emph{Harder-Narasimhan reduction}, satisfying the following
conditions:
\begin{enumerate}
    \item The associated $M$-bundle $\E_P\times^P M$ is semistable.
    \item For every nonzero character
    $\chi\in X^*(P/Z_G)\cap\mathbb{N}\Delta$, we have
    $\deg(\chi_*\E_P)>0$.
\end{enumerate}
 We call this slope vector the \emph{Harder-Narasimhan vector} of $\mathcal{E}$ and denote it by $\nu_{\mathcal{E}}$. Following Fargues \cite{F}, we also denote by $c_{1}^{G}(\mathcal{E})\in \pi_{1}(G)_{\Gamma}$ the first Chern class of $\E$. For $[b]\in B(G)$, we have
\[
\nu_{\mathcal{E}_b}=w_{0}(-[\nu_b]),
\qquad
c_{1}^{G}(\mathcal{E}_b)=-\kappa_{G}([b]).
\]

\begin{rmk}
    Let $M_b$ be the centralizer of $[\nu_b]$. Then $P=MB$ where $M$ is the $w_{0}$-conjugate of $M_b$.
\end{rmk}

   The following lemma will be used frequently in the sequel.
\begin{lem}[{\cite[Lemma 2.4]{CFS}}]\label{lem-parabolic-reduction}
   Let $\E$ and $\E'$ be two G-bundles on X with a modification     $\E|_{X\setminus\{\infty\}}\stackrel{\simeq}{\to}  \E'|_{X\setminus\{\infty\}}$.  Then for any parabolic subgroup P of G, we have a bijection
  \[
  \{\text{reductions of }\E\text{ to }P\}
  \stackrel{\sim}{\longrightarrow}
  \{\text{reductions of }\E'\text{ to }P\}.
\]
\end{lem}

We also have the notion for a reduction of $b\in G(\breve{F})$.

\begin{defn}[{\cite[Definition 2.5]{CFS}}]
Let $b\in G(\breve{F})$ be an element. For a Levi subgroup $M$  of $G$, a reduction of $b$ to $M$ is an element $b_M\in M(\breve{F})$ together with an element $g\in G(\breve{F})$, such that $b=gb_M\sigma(g)^{-1}$. Such a reduction $(b_M,g)$ is considered to be equivalent to $(h b_M \sigma(h)^{-1}, gh^{-1})$ for any $h\in M(\breve{F})$. We sometimes write a reduction $(b_{M},g)$ for the equivalence class of reductions $(b_{M},g)$. We use the same notation and terminology for parabolic subgroups.
\end{defn}

\subsubsection{Parabolic Newton strata}
Let $P\subset G$ be a parabolic subgroup with a Levi decomposition $P=U\rtimes M$, where $U=R_{u}P$ and $M$ is the Levi quotient.  The maps $M\leftarrow P \rightarrow G$ induce a natural diagram \[\begin{tikzcd}
	{\Bun_{M}} & {\Bun_{P}} & {\Bun_G}
	\arrow["{\q}"', from=1-2, to=1-1]
	\arrow["{\pe}", from=1-2, to=1-3]
\end{tikzcd}\] 
Let $b_{M}\in M(\breve{F})$ and fix a section  $M\subset P$. Let $b$ and $b_P$ be the images of $b_M$ in  $G(\breve{F})$ and  $P(\breve{F})$.

\begin{lem}\label{lem-automorphism-P-bundle}
   If the adjoint action of  $[\nu_{b_M}]$ on $\mathrm{Lie}(U)$  has non-positive weights,  $\Bun_{P}^{[b_M]} \simeq [*/\tilde{P}_b]$ where $\tilde{P}_b =\underline{\Aut}(\E_{b_P})$.   And we have an exact sequence of $v$-sheaves:
\[1\to \tilde{G}_{b}^{>0} \to \tilde{P}_{b} \to  \underline{P_{b}(F)} \to 1. \]Here $P_{b} \subset G_{b}$ is a parabolic subgroup over $F$ which  is the automorphism group of the $P$-isocrystal $b_P$. In particular,
\begin{enumerate}[(1)]
    \item If the adjoint action of $[\nu_{b_M}]$ on $\mathrm{Lie}(U)$ has strictly negative weights, $\Bun_{P}^{[b_M]} \simeq \Bun_{G}^{[b]}$.
   
    \item  If the Newton point $[\nu_{b_M}]$ is central in $G$, $\Bun_P^{[b_M]} \simeq [*/P_{b}(F)]$.
\end{enumerate}
\end{lem}

\begin{proof}
The first statement follows from Proposition \ref{prop-properties-Bun_H} and \cite[Proposition II.2.5(ii)-(iii) and II.2.7 (GAGA)]{FS}. Now we study the automorphism group $\tilde{P}_{b}$. For $S\in \AffPerf_{k}$,
we consider the $X_{S}^{\alg}$-group scheme:
 \[\mathcal{Q}_{b_{M},S}:=\E_{b_M} \times^M P \]where $M$ acts on $P$ by conjugation.
 Then $\tilde{P}_{b}(S)=\mathcal{Q}_{b_{M},S}(X_{S}^{\alg}) \subset \tilde{G}_{b}(S)$. For $\lambda \in \Q_{\ge 0}$, let $\tilde{P}_{b}(S)^{\ge \lambda}=\tilde{G}_{b}(S)^{\ge \lambda} \cap \tilde{P}_{b}(S)$ and $\tilde{P}_{b}(S)^{> \lambda}=\bigcup_{\lambda'>\lambda}\tilde{P}_{b}(S)^{\ge \lambda'} $. Then $\tilde{P}_{b}$ admits a filtration $(\tilde{P}_{b}^{\ge \lambda})_{\lambda \ge 0}$ and 
 \[\tilde{P}_{b}/\tilde{P}_{b}^{>0} \simeq \underline{P_{b}(F)} .  \]
 As $[\nu_{\E_{b_M}}]=[\nu_{\E_b}]$, we have $\tilde{P}_{b}^{>0}=\tilde{G}_{b}^{>0}$. Then we have an exact sequence of $v$-sheaves:
\[1\to \tilde{G}_{b}^{>0} \to \tilde{P}_{b} \to  \underline{P_{b}(F)} \to 1. \]When the adjoint action of $[\nu_{b_M}]$ on $\mathrm{Lie}(U)$ has strictly negative weights, $M$ contains the centralizer of $[\nu_{b_M}]$ in $G$, $P_{b}=G_{b}$ and hence $\tilde{P}_{b}=\tilde{G}_{b}$. When $[\nu_{b_M}]$ is central in $G$, $\tilde{G}_{b}^{>0}=\tilde{P}_{b}^{>0}=1$ and hence $\tilde{P}_{b}=\underline{P_{b}(F)}$. \end{proof}

\section{\texorpdfstring{$\Bpdr$}{}-affine Grassmannians }\label{sec-bdr-affinegrassmannian}
In this section, we recall some facts about the
$\Bpdr$-affine Grassmannian for a connected linear algebraic group $H$ over $F$. In particular, we focus on the $\Bpdr$-affine Grassmannian for a connected reductive group $G$ (cf.\cite[$\S$$\S$19-20]{SW}) and its parabolic subgroup $P$ (cf.\cite[$\S$VI]{FS}).

Let $H$ be a connected linear algebraic group over $F$. Note that $\Perf_{k /\Spd F} \simeq \Perf_{k /\Spd \breve{F}}$. For $S=\Spa(R,R^+)\in\AffPerf_{k/\Spd\breve F}$, let
$R^\sharp$ denote the untilt determined by its structure map $S\to  \Spd \breve{F}$. Let $\Bpdr (R^\sharp)$ and $\Bdr(R^\sharp)$ denote the rings of de Rham periods. The loop group and the positive loop group of $H$ are the group functors over $\Spd \breve{F}$ given by
\[
LH(S)=H(\Bdr(R^\sharp)),
\qquad
L^+H(S)=H(\Bpdr(R^\sharp)).
\]

\begin{defprop}[{\cite[\S19, 20]{SW}}]
Recall that the $B_{\mathrm{dR}}^+$-affine Grassmannian
$\mathrm{Gr}_{H} \to \Spd \breve{F}$
is a $v$-sheaf over $\Spd \breve{F}$ admitting the following equivalent
descriptions.

\begin{enumerate}
  \renewcommand{\labelenumi}{(\arabic{enumi})}

  \item It is the étale  quotient
  $LH/L^+  H$. 
  \item It is a functor whose $S = \operatorname{Spa}(R,R^+)$-points are the set of isomorphism classes of pairs $(\Fc, \alpha)$, where $\Fc$ is an $H$-torsor on $\Spec \Bpdr (R^\sharp)$ and $\alpha$ is a trivialization of $\Fc $ over $\Spec \Bdr (R^\sharp)$.

\end{enumerate}
\end{defprop}

\begin{proof}
The equivalence follows from the same proof in \cite[Proposition 19.1.2]{SW}.
\end{proof}

The following proposition is the analogue of the result in the reductive case.

\begin{prop}[{\cite[Proposition 20.2.2]{SW}, \cite[Theorem 5.4(1)]{HK}}] The $\Bpdr$-affine Grassmannian $\Gr_H $ is a partially proper small $v$-sheaf over $\Spd\, \breve{F} $. \end{prop}

\begin{proof} 
It follows from \cite[Proposition 20.2.2]{SW} in the reductive case and \cite[Theorem 5.4(1)]{HK} in the non-reductive case.
\end{proof}

\subsection{Schubert cells in the \texorpdfstring{$\Bpdr$}{}-affine Grassmannians}
Fix a decomposition $H=U\rtimes M$, where $U=R_{u}H$ and $M$ is the reductive quotient. Choose a Borel pair $T_{\bar F} \subset B_{\bar F} \subset H_{\bar F}$ with the induced Borel pair $T_{\bar F} \subset B_{M,\bar F} \subset M_{\bar F}$ where $B_{M,\bar F} \colon = B_{\bar F} \cap M_{\bar F}$. We identify the  geometric conjugacy classes of cocharacters of $H_{\bar F}$ with those of $M_{\bar F}$ via the natural map $H\to M$, and equip them with the Bruhat order $\le$ for $M$. Let $C$ be an algebraically closed perfectoid field over $\bar F$ and we write $\Gr_{H,C}$ and $\Gr_{M,C}$ for the base changes of $\Gr_{H}$ and $\Gr_{M}$ to $\Spd C$, respectively. Similarly, we write $L_C^{(+)}H$ and $L_C^{(+)} M$ for the base changes of $L^{(+)}H$ and $L^{(+)}M$ to $\Spd C$. For convenience, we set $\Bpdr := \Bpdr(C)$ and $\Bdr := \Bdr(C)$. Let $\xi$ be a generator of the kernel of $\Bpdr \to C$. 

Fix a dominant cocharacter $\mu \in X_{*}(T_{\bar F})^{+}$. The Schubert cell $\Gr_{H,\mu} \subset  \Gr_{H,C}$ is defined by the condition that a map $S\to \Gr_{H,C} $  factors through $\Gr_{H,\mu}$ if and only if for any geometric point $x\colon\Spa(C',C'^+ ) \to S $, we have $x\in H(\Bpdr(C'^{\sharp})) \mu(\xi)^{-1} H(\Bpdr(C'^{\sharp}))/H(\Bpdr(C'^{\sharp}))$. Similarly, $\Gr_{H,\le\mu}\subset\Gr_{H,C}$ is the subfunctor
defined by the condition that every geometric point lies in
$\Gr_{H,\mu'}$ for some $\mu'\le\mu$.

From the Cartan decomposition of $\Gr_{M,C}$, we have the following inclusions:
\[\Gr_{H,\mu} \subset \Gr_{H,C} \times_{\Gr_{M,C}}\Gr_{M,\mu} \]
resp.
\[\Gr_{H,\le \mu} \subset \Gr_{H,C} \times_{\Gr_{M,C}}\Gr_{M,\le \mu}. \]

\begin{prop}\label{prop-Schubert-cell-Grassmannian}
Let $E$ be  the reflex field of $\{ \mu \}$ and $\breve{E}= \widehat{E^{un}}$. The Schubert cell $\Gr_{H, \mu}$ is a locally spatial diamond over $\Spd \breve{E}$ and $\Gr_{H, \mu} \subset \Gr_{H,\Spd \breve{E}} \times_{\Gr_{M,\Spd \breve{E}}}\Gr_{M, \mu}$ is a closed immersion.
\end{prop}

\begin{proof}
    It follows from \cite[Theorem 5.0.4]{HK}.
\end{proof}

\begin{rmk}
   Our convention for $\Gr_{H,\mu}$ is equal to this up to a minus sign in  \cite{HK}. In the reductive group case, our definition is the same as \cite{CS}, but equal to \cite{SW} up to a minus sign. 
\end{rmk}

\begin{rmk}
By choosing a faithful representation of $H$
    and applying \cite[Lemma 5.1.1]{HK} and
    \cite[Proposition 11.10]{Sch2}, we know
    $\Gr_{H,\leq\mu}$ is a diamond over $\Spd\breve{E}$.
    But we do not know whether it is locally spatial in general.
\end{rmk}

\subsection{Newton strata on Schubert cells}
\subsubsection{Modification of \texorpdfstring{H}{}-bundles}
For $S=\Spa(R,R^+) \in \AffPerf_{k}$ with an untilt $S^{\sharp}$ over $\Spd \breve{F}$, this untilt corresponds to a closed effective Cartier divisor $S^{\sharp}\subset \Y_{(0,\infty)}(S)$ and hence to a divisor on $X_S$.  Let $\E, \E'$ be $H$-torsors on  $X_S$ with a closed Cartier divisor $S^{\sharp}$. Recall that a modification $f:\E \dashrightarrow \E'$ at $S^{\sharp}$ is an isomorphism of the $H$-torsors:
\[f:\E|_{X_S \backslash S^{\sharp}}\xrightarrow{\sim}\E'|_{X_{S}\backslash S^{\sharp}} \]
which is meromorphic along $S^{\sharp}$ (cf.\cite[$\S$III]{FS}). We use the same notation $\E$ and $\E'$ for $H$-torsors over $X_{S}^{\alg}$ and we write $D_{S^\sharp}=\Spec R^\sharp$ for the divisor
defined by the untilt $S^{\sharp}$ and $U_{S}:=X_{S}^{\alg} \setminus D_{S^\sharp}$ which  is affine. By GAGA, if we work on the algebraic Fargues-Fontaine curve
$X_S^{\alg}$, a modification $f\colon \E\dashrightarrow\E'$ at $D_{S^\sharp}$ is just an isomorphism $\E|_{U_S}\xrightarrow{\sim}\E'|_{U_S}$,
with no additional meromorphic condition. And we call $f^{-1}$
the dual modification of $f$.

For $b\in H(\breve{F})$, we use the same notation $\E_{b}$ for the $H$-torsor over $X_{S}$ and $X_{S}^{\alg}$. Then $\Gr_{H}$ can be considered as the moduli space of modifications of the $H$-torsor $\E_{b}$. 

\begin{prop}\label{prop-moduli-descrip-Grassmannina}
Fix $b\in H(\breve{F})$. For $S\in \AffPerf_{k/\Spd \breve{F}}$,
    $\Gr_{H}(S)$ is identified with the set of equivalence classes of 
    modifications of the $H$-bundle $\E_{b}$ over the Fargues-Fontaine curve $X_{S}^{\alg}$(resp. $X_S$).
     \[ \Gr_{H}(S):=\{(\E,f)|f:  \E_{b} \dashrightarrow \E \}/\simeq \]
    where $f$ is a modification at $D_{S^{\sharp}}$(resp. $S^{\sharp}$). Two such pairs $(\E, f)$ and $(\E',f')$ are equivalent if there exists an isomorphism $g\colon \E \to \E'$ such that $f'=g\circ f$.
\end{prop}
\begin{proof}
By GAGA, we only need to prove the case for $X_{S}^{\alg}$.
Let $\hat{\E}_b$ be the formal completion of $\E_{b}$ along $D_{S^{\sharp}}$ which is an $H$-torsor on $\Spf \Bpdr(R^{\sharp})$. It can be also seen as an $H$-torsor on $\Spec \Bpdr(R^{\sharp})$. 
From the Tannakian formalism and the equivalence between $B$-pairs over $R^{\sharp}$(cf. \cite{Han1}) and vector bundles on $X_{S}^{\alg}$, it remains to prove $\hat{\E}_{b}$ can be trivialized.  From the construction of $\E_{b}$ on $X_{S}$, we know the pullback of $\E_{b}$ to $S^{\sharp}$ is trivial and hence the pullback of $\E_{b}$ to $D_{S^{\sharp}}$ is trivial by GAGA. Then it follows from the proof of \cite[Proposition 19.1.2]{SW}. \end{proof}

This description gives rise to a Beauville-Laszlo uniformization map:
\[ \BL_{b}: \Gr_{H} \to \Bun_{H} . \]Let $C$ be a complete algebraically closed field over $\breve{F}$. We write $\E_{b,x}\colon =\BL_{b}(x)$ for $x\in \Gr_{H}(C,C^+) $. Moreover, $\Gr_{H}$ admits a left action of the automorphism group $\Aut(\E_{b})$, given by $ g \cdot x =[f_{x}\circ g^{-1}]$, where 
$g \in  \Aut(\E_{b})$, $x\in \Gr_{H}(C,C^{+})$ which corresponds to a modification $f_{x}\colon\E_{b} \dashrightarrow \E_{b,x}$. Moreover, the construction of $\E_{b,x}$ depends on $b$ as an element in $H(\breve{F})$ (cf. \cite[Remark 1.13]{CT1}).

Let $\mu \in X_{*}(T_{\bar{F}})^{+}$. We say that a modification of $H$-bundles $f\colon\E_{b} \dashrightarrow \E$ over $X_{S}^{\alg}$ is of type $\mu$ if the associated point $S\to \Gr_{H}$ factors through $\Gr_{H,\mu}$.

\begin{defn}\label{def-Newton-strata-general-group}
    For $[b']\in B(H)$, the $[b']$-stratum
    \[ \Gr_{H,(\le)\mu,b}^{[b']}\colon =\Gr_{H,(\le)\mu} \times_{\Bun_H} \Bun_{H}^{[b']}  \]is called the \emph{Newton stratum} of $\Gr_{H,(\le)\mu}$ if it is non-empty. And if $[b']$ is basic, we call it the \emph{admissible locus} or \emph{$p$-adic period domain} and we write $\Gr_{H,(\le)\mu,b}^{a}$.
\end{defn}

Let $E$ be the reflex field of $\{ \mu\}$.  The Newton stratum $\Gr_{H, \mu,b}^{[b']}$ is a locally spatial diamond over $\Spd \breve{E}$ from Proposition \ref{prop-Schubert-cell-Grassmannian} and Proposition \ref{prop-properties-Bun_H}, but we only know $\Gr_{H, \le \mu,b}^{[b']}$ is a diamond over $\Spd \breve{E}$.
\begin{rmk}
     When $H=G$ is reductive, $\Gr_{G,(\le)\mu,b}^{[b']}$ is a locally spatial diamond over $\Spd \breve{E}$ and $\BL_{b}$ gives a Newton stratification on $\Gr_{G,(\le) \mu}$, but for a non-reductive group $H$, the equality
     \[ \Gr_{H,(\le)\mu }(C)= \coprod_{[b']\in B(H)} \Gr_{H,(\le)\mu, b }^{[b']}(C)   \]does not hold in general. Instead, let $[b'_{M}]\in B(M)$ be the image of $[b']\in B(H)$ and $\Gr_{H,(\le)\mu,b}^{[b'_{M}]}\colon = \Gr_{H,(\le) \mu} \times_{\Bun_{H}}\Bun_{H}^{[b'_M]}$, we obtain a stratification of $\Gr_{H,(\le)\mu}$ by $\Gr_{H,(\le)\mu,b}^{[b'_{M}]}$.

\end{rmk}

\subsubsection{Compatibility with inner forms}\label{subsubsec-inner}
Let $b_{0} \in H(\breve{F})$ be basic. From Proposition \ref{prop-properties-Bun_H}, we have an isomorphism of $v$-stacks $\Bun_{H}\simeq  \Bun_{H_{b_0}}\colon \E \to \underline{\Isom}(\E_{b_0},\E)$.  Also the identity map $H_{\breve{F}} = H_{b_{0}, \breve{F}}$ gives a bijection $B(H)\to B(H_{b_0})\colon [b] \to [bb_{0}^{-1}]$ and induces an isomorphism $\Gr_{H,\breve{F}}\simeq \Gr_{H_{b_0},\breve{F}}$. Let $[b], [b']\in B(H)$ such that $\Gr_{H,(\le )\mu,b}^{[b']} \ne \emptyset$. We have an isomorphism of diamonds $\Gr_{H, (\le) \mu} \simeq \Gr_{H_{b_0} ,(\le) \mu}$ over $\Spd \breve{E}$ which is compatible with Beauville–Laszlo map from the precise description of $\Bun_{H}\simeq \Bun_{H_{b_0}}$ and Proposition \ref{prop-moduli-descrip-Grassmannina}. Then we have the isomorphism  of diamonds over $\Spd \breve{E}$:
\[ \Gr_{H,(\le) \mu, b}^{[b']} \simeq \Gr_{H_{b_0},(\le) \mu, bb_{0}^{-1}}^{[b'b_{0}^{-1}]} .\]

\subsubsection{Compatibility with ad-isomorphisms}
In this subsubsection, we assume that $H=G$ is reductive. Recall from \cite{Kot2} that an $F$-homomorphism $f\colon G\to G'$
is an ad-isomorphism if the center $Z_{G}$ of $G$ is mapped to the center $Z_{G'}$ of $G'$ and the induced
homomorphism $G_{\ad} \stackrel{\sim}{\to} G'_{\ad}$ between the adjoint groups is an isomorphism. Let $f\colon G\to G'$ be an ad-isomorphism and $\pi: \Gr_{G}\to \Gr_{G'}$ be the morphism induced by $f$. Let $[b_1]\in B(G) $ and $[b_{1}']=f([b_1]) \in B(G')$, $\{\mu\}$ be a geometric conjugacy class of cocharacters of $G$ and $\{\mu'\}=f(\{\mu\})$. Let $E'$ be the reflex field of $\{\mu'\}$ and we have $E' \subset E$.

The  map $\pi\colon \Gr_{G} \to \Gr_{G'}$ is compatible with Newton stratification on both sides in the following
sense.
\begin{lem}\label{lem-Bdr-affine-adjoint}
    The map $\pi\colon \Gr_{G} \to \Gr_{G'}$ induces an isomorphism of locally spatial diamonds over $\Spd \breve{E}$, 
    \[
\Gr_{G,(\le) \mu}\stackrel{\sim}{\to}
\Gr_{G',(\le) \mu'}\times_{\Spd \breve{E'}} \Spd \breve{E}.
\]Moreover, suppose $\Gr_{G',\le \mu',b_{1}'}^{[b_{2}']} \neq \emptyset $ for some $[b_{2}']\in B(G')$, then $\pi$ induces an  isomorphism of locally spatial diamonds over $\Spd \breve{E}$,
    \[\Gr_{G,(\le) \mu,b_1}^{[b_{2}]} \simeq \Gr_{G', (\le) \mu',b_{1}'}^{[b_{2}']} \times_{\Spd \breve{E'}} \Spd \breve{E}\]where $[b_{2}]\in B(G)$ is the unique element which is mapped to $[b_{2}']$ via $B(G) \to B(G')$ and satisfies $\kappa_{G}(b_2)=\kappa_{G}(b_1)-\mu^{\sharp}$ in $\pi_{1}(G)_{\Gamma}$.

\end{lem}
\begin{proof}
For the first assertion, it follows from \cite[Proposition 4.16]{Lou}. For the second assertion, the existence and uniqueness of $[b_{2}]$  is due to  Kottwitz \cite[Proposition 4.10]{Kot2}. Note that for any $x \in \Gr_G(C,C^+)$, \[\E_{b_{1}',\pi(x)}=\E_{b_{1},x}\times^{G}G'. \]and
\[
  c_1^G(\E_{b_1,x})
  =\mu^\sharp-\kappa_G([b_1]).
\]
Hence the second assertion follows from
the uniqueness of $[b_2]$.\end{proof}

\subsubsection{Moduli of local Shtukas}
For $b, b'\in H(\breve{F})$, let $\mu \in X_{*}(T_{\bar{F}})^{+}$ and fix a section $M\subset H$. Let $E$ be the reflex field of $\{ \mu \}$. We define the moduli of local Shtukas $\Sht(H,b,b',\mu)_{\infty}$ following \cite[Definition 2.1]{Ima}.

\begin{defn}
We define the presheaf $\Sht(H,b,b',\mu)_{\infty}$
by sending $S=\Spa(R,R^+)
\in \Perf_{k/\Spd \breve{E}}$
to the set of isomorphism classes of the following objects:

\begin{itemize}
  \item an $H$-torsor $\E$ on $\Y_{(0,\infty)}(S)$
  with an isomorphism
  \[
    \varphi_{\E} \colon
    (\varphi_S^*\E)\big|_{
      \Y_{(0,\infty)}(S)\setminus S^\sharp}
    \simeq
    \E \big|_{
       \Y_{(0,\infty)}(S)\setminus S^\sharp}
  \]
  which is meromorphic along the Cartier divisor
  $ S^\sharp \subset \Y_{(0,\infty)}(S)$ defined by the structure map $S\to \Spd \breve{E}$ and the relative position of $\varphi_S^*\mathcal{E}$ and
  $\E$ at $S^\sharp$ is bounded by
  $\mu$ geometrical pointwisely,
  \item an isomorphism 
  \[
    \iota_{[r,\infty)} \colon
    \E \big|_{\Y_{[r,\infty)}(S)}
    \simeq H \times\Y_{[r,\infty)}(S)
  \]
  for large enough $r$ under which $\varphi_{\E}$
  is identified with $b\times\varphi_S$ and an isomorphism
  \[
    \iota_{(0,r']} \colon
    \E\big|_{\Y_{(0,r']}(S)}
    \simeq H \times\Y_{(0,r']}(S)
  \]
  for small enough $r'$ under which $\varphi_{\E}$
  is identified with $b'\times\varphi_S$.
\end{itemize}
\end{defn}

We have a period map 
\[ \pi_{H,b',\mu}\colon \Sht(H,b,b',\mu)_{\infty}\to  \Gr_{H,\le \mu}   \]defined by forgetting $\iota_{(0,r']}$. This period map is a  $\tilde{H}_{b'}$-torsor over a diamond $\Gr_{H,\le\mu, b}^{[b']}$ by Proposition \ref{prop-properties-Bun_H}, and then $\Sht(H,b,b',\mu)_{\infty}$ is
a diamond by \cite[Proposition 11.6]{Sch2}.

The restrictions 
$\E|_{\Y_{(0,r']}(S)}$ and $\E|_{\Y_{[r,\infty)}(S)}$ descend to $H$-torsors $\E_{b'}$ and $\E_{b}$ over the relative Fargues-Fontaine curve $X_{FF,S}$, respectively. Then we can view $\Sht(H,b,b',\mu)_{\infty}$ as the moduli space
parameterizing modifications \[\E_{b} \dashrightarrow \E_{b'} \]of $H$-bundles on the Fargues-Fontaine curve $X$ with meromorphy condition bounded by $\mu$. Then this has commuting actions of $\tilde{H}_b$ and
$\tilde{H}_{b'}$ coming from automorphisms of $\E_b$
and $\E_{b'}$, respectively. Moreover, the equalities
$bb^\sigma(b^{-1})^\sigma = b$ and
$(b')^{-1}b'(b')^\sigma = (b')^\sigma$ induce the isomorphisms
$t_b \colon \E_{b^\sigma} \simeq \E_b$ and
$t_{b'} \colon \E_{b'} \simeq \E_{(b')^\sigma}$.
Thus we have a Weil descent datum of
$\Sht(H,b,b',\mu)_{\infty}$ defined by
\[
\begin{aligned}
\Sht(H,b,b',\mu)_{\infty}
  &\longrightarrow \Sht(H,b^\sigma,(b')^\sigma,\mu)_{\infty} \\
f &\longmapsto t_{b'} \circ f \circ t_b.
\end{aligned}
\] 
We denote by
\[
\mathring{\Sht}(H,b,b',\mu)_\infty
\]
the open subdiamond whose meromorphy condition is $\mu$.

We have a natural inverse morphism
    \[\mathrm{inv}\colon \Sht(H,b,b',\mu)_{\infty} \stackrel{\sim}{\to} \Sht(H, b',b,\mu^{-1})_{\infty} \]which is compatible with the action of $\tilde{H}_{b} \times \tilde{H}_{b'}$. And hence we have another period map \[ \pi_{H,b,\mu^{-1}}\circ \mathrm{inv}\colon  \Sht(H,b,b',\mu)_{\infty} \to \Gr_{H,\le \mu^{-1},b'}^{[b]}\]which is a $\tilde{H}_{b}$-torsor on $\Gr_{H,\le \mu^{-1},b'}^{[b]}$.

\subsection{Non-emptiness criterion of the Newton stratum for reductive groups}In this subsection, we assume $H=G$ is reductive. Let $A_{Z}(G,\mu)$ be the subset of $B(G)$ consisting of those $[b]$ such that $\mu^{\diamond}_{\mathrm{ad}} \ge [\nu_{b}]_{\mathrm{ad}}$. Here, the subscript `ad' denotes the image under the natural projection $X_{*} (T)_{\mathbb{Q}} \to X_{*}(T_{\mathrm{ad}})_{\mathbb{Q}}$.

\begin{prop} \label{Prop-prop-Newton-strata} 
Let $[b]\in B(G)$ and set $\varepsilon =\kappa_{G}([b])-\mu^{\sharp}$ and $\delta=[\nu_{b}]-w_{0}\mu^{\diamond}$.
    \begin{enumerate}
    \item  If the Newton stratum $\Gr_{G,\mu,b}^{[b']}$ is non-empty, $[b']\in B(G,\varepsilon, \delta)$. The converse holds if $[b]$ is basic.
    
    \item  The admissible locus $\Gr_{G,\mu,b}^{a}$ is non-empty if and only if $[b]\in A_{Z}(G,\mu)$.
        
    \end{enumerate}
\end{prop}

\begin{proof}
\begin{enumerate}

\item Let $[b'] \in B(G)$ such that $\Gr_{G,\mu,b}^{[b']}\ne \emptyset $. Then $\kappa_{G}([b'])=\kappa_{G}([b])-\mu^{\sharp}$  from \cite[Lemma 3.5]{CS}. For the inequality on the Newton point, when $G=\mathrm{GL}_n$ and $\mu$ is minuscule, it follows from \cite[Proposition 3.3.2]{Hong}. In the non-minuscule case, we can deduce it using a Demazure-resolution. For a general group $G$, each representation
$\rho\colon G\to\mathrm{GL}(V)$ turns the modification into a
modification of vector bundles. Since the partial order on the set of Newton points  can
be checked on all such representations by \cite[Lemma 2.2(iv)]{RR}, we can reduce to the case of $\mathrm{GL}_n$. The last statement follows from \cite[A.10]{Ra} (or \cite[Proposition 5.2]{CFS}) in the minuscule case  and \cite[Corollary 5.20]{Vi} in the non-minuscule case. 

\item From Lemma \ref{lem-Bdr-affine-adjoint} we can reduce to the adjoint case. Let $[b_0]\in B(G)$ be the unique basic class such that $\kappa_G([b_0])=\kappa_G([b])-\mu^\sharp$.
Then it follows from (1) above as $\Gr_{G,\mu,b}^{a} \ne \emptyset$ if and only if $\Gr_{G,\mu^{-1},b_{0}}^{[b]} \ne \emptyset $.
\end{enumerate}
\end{proof}
 
\subsection{The case of parabolic subgroups}
Let $P\subset G$ be a parabolic subgroup over $F$ with Levi factor $M$.
In this subsection, we study the $\Bpdr$-affine Grassmannian for parabolic subgroup $P$ following \cite[$\S$VI]{FS}. Let $U=R_u(P)$ and let $M^{\ab}$ denote the cocenter of $M$. As in $\S$3.1, choose a maximal torus $T$ of $M$
and a Borel subgroup $B_{\bar F}$ of $G_{\bar F}$ such that
\[
T_{\bar F}\subset B_{\bar F}\subset P_{\bar F}.
\]
We denote the corresponding sets of $G$ and $M$-dominant cocharacters by \(X_*(T)^+\) and \(X_*(T)^+_M\), respectively, and their Bruhat orders by \(\le\) and \(\le_M\). 

\subsubsection{The generalized semi-infinite orbits}\label{gen-semi-infinite}

Let $C$ be an algebraically closed perfectoid field over $\bar F$  and $\Spd(C)=\Spd(C,O_{C})$. For $\lambda \in X_{*}(T)_{M}^+$, the fiber product 
\[ \Gr_{P,C}   \times_{\Gr_{M,C}} \Gr_{M,\lambda} \]is called the generalized semi-infinite orbit and we denote it by $S_{P,\lambda}$. When $P=B$, this is called a semi-infinite orbit which has been studied in Geometric Satake equivalence(cf. \cite[$\S$VI]{FS}, \cite{MV}). 

Consider the following map:
 \[ \Gr_{P,C}\longrightarrow \mathrm{Gr}_{M,C}\longrightarrow \mathrm{Gr}_{M^{\ab},C} \]
And there is an isomorphism of $v$-sheaves: \[ \mathrm{Gr}_{M^{\ab},C} \to X_{*}(M^{\ab}): [v(\xi)^{-1}] \to v, \, \forall v \in X_{*}(M^{\ab})\]
For $v\in X_*(M^{\ab})$, let
 \[
\mathrm{Gr}_{P}^v\subset \mathrm{Gr}_{P,C}
\]
be the open and closed subfunctor of $\mathrm{Gr}_{P,C}$ obtained as the preimage.

\begin{prop}[{\cite[Proposition VI.3.1]{FS}\label{prop-generalised-semiinfinite-orbit}}]
  The map $\Gr_{P,C}\to \Gr_{G,C} $ is bijective on geometric points. For each $v\in X_{*}(M^{\ab})$, the induced map $\Gr_{P}^{v} \to \Gr_{G,C}$ is a locally closed immersion. The union $\bigcup_{v \le v'} \Gr_{P}^{v'}$ is closed in $\Gr_{G,C}$. Here the partial order $\le$ on $X_{*}(M^{\ab})$ is induced from $\le $ on $X_{*}(T)$. 

\end{prop}
For $\lambda \in X_{*}(T)_{M}^{+}$, we have $S_{P,\lambda} \subset \Gr_{P}^{\bar{\lambda}}$ where $\bar{\lambda}$ is the image of  $\lambda$ in $X_{*}(M^{\ab})$. So $S_{P,\lambda} \subset \Gr_{G,C}$ is a locally closed immersion.

\subsubsection*{The generalized Mirković-Vilonen Intersections}
Let $\mu \in X_* (T)^+$ be a $G$-dominant cocharacter and $\lambda \in X_* (T)_{M}^+$ be an $M$-dominant cocharacter.
We consider the intersection $S_{P,\lambda}\cap \Gr_{G,\mu}$ which is defined by the condition that a map $S\to \Gr_{G,C}$ 
 factors through $S_{P,\lambda}\cap \Gr_{G,\mu}$ if and only if for any geometric point $x\colon \Spa(C',C'^{+})\to S$,  the corresponding point of $\Gr_{G,C}$ lies in
\[
  U(\Bdr(C'^\sharp)) M(\Bpdr(C'^\sharp))
  \cdot[\lambda(\xi)^{-1}]
  \cap G(\Bpdr(C'^\sharp))
  \cdot[\mu(\xi)^{-1}].
\]
Set \[S_{M}(\mu):=\{\lambda \in X_* (T)_{M}^+ | \, S_{P,\lambda}\cap \Gr_{G,\mu} \neq \emptyset \}.\]
We use the notation $\Gr_{P, \lambda}^{\mu}$ for the intersection $S_{P,\lambda}\cap \Gr_{G,\mu}$. For $\lambda \in S_{M}(\mu)$,  $q_{\mu}: \Gr_{P,\lambda}^{\mu} \to \Gr_{G,\mu}$ is a locally  closed immersion. Also we have a projection $\pr_{\lambda}: \Gr_{P,\lambda}^{\mu} \to \Gr_{M,\lambda}$ and there is a correspondence:
\[\begin{tikzcd}
	& {\Gr_{P,\lambda}^{\mu}} \\
	{\Gr_{M,\lambda}} && {\Gr_{G,\mu}}
	\arrow["{\pr_{\lambda}}"', from=1-2, to=2-1]
	\arrow["{q_{\mu}}", from=1-2, to=2-3]
\end{tikzcd}\]

We collect some properties of $S_{M}(\mu)$.                                                                  \begin{lem}\label{lem-S_Mmu-set}
    \begin{enumerate}
    \item  $\lambda \in S_{M}(\mu)$ if and only if 
    \[ U(\Bdr(C'^{\sharp} )) \lambda(\xi)^{-1} \cap  G(\Bpdr(C'^{\sharp} ))\mu(\xi)^{-1} G(\Bpdr(C'^{\sharp} )) \ne \emptyset  \]for a geometric point $ \Spa(C',C'^{+})\to \Spd(C)$. Moreover, the above proposition doesn't depend on the choice of $C'$.
        \item There are inclusions of finite sets:
        \[ \Sigma(\mu)_{M-max}\subset S_{M}(\mu) \subset \Sigma (\mu)_{M-dom}  \]
        where $\Sigma(\mu)_{M-dom}$ denotes the set of $M$-dominant cocharacters $\lambda \in X_{*}(T)$ such that $(\lambda)_{dom} \le \mu$, and $\Sigma(\mu)_{M-max}$ in $\Sigma(\mu)_{M-dom}$ denotes the set of elements that are maximal with respect to the partial order $\le_{M}$. In particular, when $\mu$ is minuscule or $M = T$ is the maximal torus, the inclusions become equalities.
        \item 
        For $\lambda \in S_{M}(\mu)$, if $\lambda =\mu $ on $\pi_{1}(M)$, we have $\lambda=\mu$. Similarly, if $\lambda=w_{0}\mu$ on $\pi_{1}(M)$, we have $\lambda=\tilde{w}_{0}\mu$, where $\tilde{w}_{0}\mu$ is the $M$-dominant representative of $w_{0}\mu$.
    \end{enumerate}
\end{lem}
\begin{proof}
(1) and (2) follow from
\cite[Lemmas 1.8 and 1.9(1)]{CT}, respectively
(cf. also \cite[Lemma 5.4.1]{GHKR}). For (3), we only need to prove the first statement because for the second statement, we know $\lambda_{M}^{-1}=\mu^{-1}$ on $\pi_{1}(M)$ where $\lambda^{-1}_{M}$ is the $M$-dominant representative of $-\lambda$, then we can apply the first statement to deduce that $\lambda=\tilde{w}_{0}\mu$. For the first statement, 
       from (1) we know $\lambda \in S_{M}(\mu)$ iff \[U(\Bdr ) \lambda(\xi)^{-1} \cap  G(\Bpdr)\mu(\xi)^{-1}G(\Bpdr) \ne \emptyset .\]   Choose one element $x$ in this set, $\lambda=\mu$ on $\pi_{1}(M)$, we consider $G\otimes_{F}\Bpdr $ which is a split reductive group over $\Bpdr$,  then we have 
        $x\in M(\Bpdr )\mu(\xi)^{-1} G(\Bpdr)$ from \cite[Lemma 2.2]{Kot3} and then $\lambda=\mu$.
 \end{proof}

Fix $\lambda \in S_{M}(\mu)$. We have some properties of $\Gr_{P,\lambda}^{\mu}$.
\begin{prop}\label{prop-pro-mv-intersection}
    \begin{enumerate}
        \item  When $\mu$ is minuscule, under the 	Białynicki–Birula map $\BB: \Gr_{G,\mu} \stackrel{\sim}{\to} \Fc(G,\mu)^{\diamond}$, the above stratification is the diamond version of the Bruhat decomposition of $\Fc (G,\mu)$.

        \item When $\lambda =w\mu  \in X_{*}(T)_{M}^+$ for some $w\in W$, $\Gr_{P,\lambda}^{\mu}$ is 
        the $L^+ P$-orbit of $[\lambda(\xi)^{-1}]$:
        \[ \Gr_{P,\lambda}^{\mu}=\Gr_{P,\lambda}.    \]
       
        \item \label{prop-pro-mv-intersection-closed} When $\lambda=\mu$, the map $\Gr_{P, \lambda} \to \Gr_{M,\lambda}$ is an isomorphism. Moreover, $\Gr_{P,\lambda} \to \Gr_{G,\mu}$ is a closed immersion.
        \item \label{prop-pro-mv-intersection-open} When $\lambda=\tilde{w}_{0}\mu $, $\Gr_{P,\lambda} \subset  \Gr_{G,\mu}$ is an open immersion.
    \end{enumerate}
\end{prop}

\begin{proof}
    \begin{enumerate}
        \item It follows from \cite[Proposition 5.1]{CT}.
        \item We only need to check this at geometric points. Let $S=\Spa(C,C^+)$ be a geometric point. Then for $\lambda=w\mu \in X_{*}(T)_{M}^+$, by \cite[Proposition 13.1]{HKM}, we have an equality:
        \[  \Gr_{P,w\mu}^{\mu}(C,C^+)=P(\Bpdr) w\mu(\xi)^{-1}G(\Bpdr)/G(\Bpdr). \]
        \item Let $\bar{\mu}$ be the image of $\mu$ in $X_{*}(M^{\ab})$. As $\lambda \le \bar\mu$
         in $X_{*}(M^{\ab})$ for any $\lambda \in S_{M}(\mu)$, we have \[
\Gr_{G,\mu}\cap
\bigcup_{v\geq\bar\mu}\mathrm{Gr}_P^v
=
\Gr_{G,\mu}\cap\mathrm{Gr}_P^{\bar\mu},
\]then 
         \[  \Gr_{G,\mu}\cap \Gr_{P}^{\bar \mu} \subset \Gr_{G,\mu}  \]
         is a closed immersion from Proposition \ref{prop-generalised-semiinfinite-orbit}. For $\lambda \in S_{M}(\mu)$ such that $\lambda=\mu$ on $X_{*}(M^{\ab})$, we have $\mu-\lambda  \in \pi_{1}(M_{\mathrm{der}})\simeq  \pi_{1}(M)_{tor}$. We claim that $\lambda =\mu$ on $\pi_{1}(M)$. Indeed, since $\lambda \le \mu $  on $X_{*}(T)$, we can conclude that 
         $\lambda =\mu$ on $\pi_{1}(M)$. From Lemma \ref{lem-S_Mmu-set}(3), we have $\lambda=\mu$. Then 
             \[  \Gr_{G,\mu}\cap \Gr_{P}^{\bar \mu} =\Gr_{P,\mu }  \subset \Gr_{G,\mu }    \]is a closed immersion. By \cite[Proposition 11.20]{Sch2}, it suffices to show that the two maps have the same image in $\Gr_{G,\mu}$. Let $S=\Spa(C,C^+)$ be a geometric point. From (2), we have
       \begin{align*}
           \Gr_{P,\mu}(C,C^+) &=P(\Bpdr)\mu(\xi)^{-1}G(\Bpdr)/G(\Bpdr) \\
           &=M(\Bpdr)U(\Bpdr)  \mu(\xi)^{-1}G(\Bpdr)/G(\Bpdr) \\
           &=M(\Bpdr) \mu(\xi)^{-1}G(\Bpdr)/G(\Bpdr)\\
           &=\Gr_{M,\mu}(C,C^+)
       \end{align*}
       where the third equality follows from the dominance of $\mu$. 
        \item The argument is similar to that in (\ref{prop-pro-mv-intersection-closed}).
    \end{enumerate}
\end{proof}

\subsubsection{Relations with the generalized Mirković-Vilonen Intersections}
For simplicity, we assume $G$ is quasi-split here. Let $P$ be a standard parabolic subgroup of $G$ with Levi quotient $M$. Fix a section $M\subset P$. Let $b\in G(\breve{F})$, let $(b_{M}, g)$ be a reduction of $b$ to $M$ and let $b_{P} \in P(\breve{F})$ be the image of $b_{M}$. Let $\E^{G}_{b_M}$ be the $G$-bundle associated to $b_{M}\in M(\breve{F})\subset G(\breve{F})$. Then the element $g$ induces an isomorphism $\E_{b_{M}}^{G} \simeq \E_{b}$. Let $x\colon \Spa (C,C^{+}) \to \Gr_{G}$ be a
geometric point and let $y$ be the preimage of $x$ via the bijection $\Gr_{P}(C,C^+ ) \stackrel{\sim}{\to}\Gr_{G}(C,C^+ )$ given by the Iwasawa decomposition. The element $g$ also induces an isomorphism $ \E^{G}_{b_{M},x} \stackrel{\sim}{\to}\E_{b,gx}$(cf. \cite[Remark 1.13]{CT1}). By Lemma \ref{lem-parabolic-reduction}, the $P$-reduction $(\E_{b_P},g)$ of $\E_{b}$ induces a $P$-reduction $(\E_{b_P ,y},g)$  of $\E_{b,gx}$ via the modification $f_{gx}\colon \E_{b} \dashrightarrow \E_{b,gx}$.  Then we have the following lemma.

\begin{lem}[{\cite[Lemma 2.6]{CFS}, \cite[Lemma 3.10]{Vi}, \cite[Lemma 6.6]{Sh}, \cite[Proposition 1.12]{CT}}]\label{lem-P-reduction-induby-modification-geopoint}
Keep the notations above. We have a natural isomorphism:   \[  \E_{b_P , y} \times^{P} M \simeq \E_{b_{M}, \pr_{M} (y)} \]where $\pr_{M}\colon \Gr_{P}(C,C^{+})\to \Gr_{M}(C,C^{+})$ is the projection. In particular, if $y\in \Gr_{P,\lambda}^{\mu}(C,C^{+})$, let $\E_{M}=\E_{b_{P},y}\times^{P} M$, we have 
\[ \kappa_{M}(b_{M})-\lambda^{\sharp_M}=-c_{1}^{M}(\E_{M}) . \]

\end{lem}

\section{Parabolic Induction}\label{sec:Para}
\subsection{Hodge-Newton decomposability}\label{HN-decomp}
Fix $\mu \in X_{*}(T)^{+}$. First, we review the Hodge-Newton decomposable condition following \cite[$\S$3]{Ch}.

\begin{defn}\label{def-HN-decomp}
\begin{enumerate}
  
   \item A triple $(G,b,\delta)$ with $\delta\in X_*(A)^+_{\Q}$ is called Hodge-Newton decomposable (or HN-decomposable for short) if $[b]\in B(G, \varepsilon, \delta)$ with $\varepsilon=\kappa_G(b)\in \pi_1(G)_{\Gamma}$ and there exists a strict standard Levi subgroup $M$ of the quasi-split inner form $G^*$ of $G$ containing $M_b$, such that $\delta-[\nu_b]\in\langle\Phi^\vee_{0,M}\rangle_{\Q}$. Otherwise, the triple $(G,b,\delta)$ is called Hodge-Newton indecomposable (or HN-indecomposable for short).
    \item  We say the triple $(G,b,\mu)$ is HN-decomposable if $[b]\in A(G,\mu)$ and there exists a strict standard Levi subgroup $M$ of the quasi-split inner form $G^*$ of $G$ containing $M_b$, such that $\mu^{\diamond}-[\nu_b]\in\langle\Phi^\vee_{0,M}\rangle_{\Q}$. Otherwise, the triple $(G,b,\mu)$ is HN-indecomposable.
     \item The generalized Kottwitz set $B(G, \varepsilon, \delta)$ is called fully HN-decomposable if for any non-basic $[b]\in B(G,\varepsilon, \delta)$, the triple $(G,b,\delta)$ is HN-decomposable. In particular, we call a pair $(G,\mu)$  fully HN-decomposable if the Kottwitz set $B(G,\mu)=B(G,\mu^{\sharp},\mu^{\diamond})$ is fully HN-decomposable.
   
\end{enumerate}

\end{defn}

In the quasi-split case, we have the following equivalent definition for the HN-decomposability
following \cite[Lemma 4.11]{CFS}.

\begin{lem}\label{lem-HN-decomp}Suppose $G$ is quasi-split. Let  $[b]\in B(G, \varepsilon, \delta)$, $M_b$ be the centralizer of $[\nu_{b}]$ and $b_{M_b}$ be the canonical reduction of $b$ to $M_b$.
Then the following three conditions are equivalent:
\begin{enumerate}
\item The triple $(G,b,\delta) $ is HN-decomposable.

\item There exists a strict standard Levi subgroup $M$ containing $M_b$ such that $\delta -[\nu_{b_M}] \in \langle\Phi^\vee_{0,M}\rangle_{\Q} $, where $b_M$ is the reduction of $b$ to $M$ deduced from its canonical reduction to $M_b$ combined with the inclusion $M_b\subseteq M$.
\item There exists a strict standard Levi subgroup $M$ containing $w_0M_bw_0^{-1}$ such that $\tilde w_{0}\delta-[\nu_{\tilde{b}_M}] \in \langle\Phi^\vee_{0,M}\rangle_{\Q}$, where $\tilde{b}_M$ is the reduction of $b$ to $M$ deduced from its canonical reduction $w_0b_{M_b}w_0^{-1}$ to $w_0M_bw_0^{-1}$ combined with the inclusion $w_0M_bw_0^{-1}\subseteq M$ and $\tilde w_{0}\delta=(w_0\delta)_{M-dom}$ is the $M$-dominant representative in $W_Mw_0\delta$.
\end{enumerate}
\end{lem}

\begin{proof}
 Conditions (1) and (2) are equivalent by the definition of HN-decomposability. Furthermore, (2) is equivalent to (3) after conjugation by $w_0$.\end{proof}

\begin{rmk}
   We call the triple $(G,b,\delta)$ HN-decomposable for $M$ if $M$ satisfies the condition of Definition \ref{def-HN-decomp}(1). 
\end{rmk}

And we also have the following important observation about Hodge-Newton decomposability condition.

\begin{lem}\label{lem-HN-decomp2}
Let $[b] \in B(G,\varepsilon, \delta)$ with $\varepsilon=\kappa_{G}(b)\in \pi_{1}(G)_{\Gamma}$ and suppose that the triple $(G,b,\delta)$ is HN-decomposable for $M$. Let $\delta' \in X_{*}(A)_{\Q}^+$ and $[b]\in B(G,\varepsilon, \delta')$. If $\delta' \le \delta$,  the triple $(G,b,\delta')$ is also HN-decomposable for $M$.

\end{lem}

\begin{proof}
 Note that \[  \delta-[\nu_{b}] = (\delta'-[\nu_{b}]) + (\delta-\delta'),\]
where the difference $\delta-\delta'$ is a nonnegative rational linear combination of simple coroots. If $\delta -[\nu_{b}] \in \langle \Phi_{0,M}^\vee \rangle _{\mathbb{Q}}$, we also have $\delta' -[\nu_{b}] \in \langle \Phi_{0,M}^\vee \rangle _{\mathbb{Q}}$. Thus, $(G,b,\delta' )$ is also HN-decomposable for such $M$.

\end{proof}

\subsubsection{Fully Hodge-Newton decomposability condition}
In this subsection, we review the fully Hodge-Newton decomposability condition following \cite[$\S$4]{CFS}. The notion of full Hodge–Newton-decomposability was first introduced and systematically studied by Görtz, He and Nie \cite{GHN}. They gave a minute criterion  for a pair $(G,\mu)$ to be fully HN-decomposable and classified all such pairs for minuscule $\mu$.

For $\beta \in \Delta$, let $\omega_{\beta}\in \langle \Phi \rangle_\Q$ be the corresponding fundamental weight. For $\alpha \in \Delta_0$, let \[ \tilde{\omega}_\alpha =\sum_{\beta \in \Delta, \, \beta|_{A}=\alpha}  \omega_{\beta}\in X^{*}(T)_{\Q}^\Gamma=X^{*}(A)_\Q\]And we have \[  H^{1}(F,G^{*}_{\ad})=\pi_{1}(G^{*}_{\ad})_\Gamma =[\langle \Phi\rangle^\vee /\langle \Phi^\vee \rangle ]_\Gamma   \]
The isomorphism class of the inner form $G$ is then given by the class of some element $\xi \in \langle \Phi\rangle^{\vee} \subset \langle \Phi^{\vee} \rangle_\Q $. This defines a character \[ \langle (-)^\diamond , \tilde{\omega}_\alpha \rangle: H^{1}(F,G_{\ad}^{*})\to \Q/\Z \]
And we note $\{-\}:\Q/\Z \to [0,1)$ the fractional part lift. Then we have a minute criterion of the fully HN-decomposable condition.
\begin{prop}[{\cite[Proposition 4.12]{CFS}, \cite[Theorem 3.3]{GHN}}]\label{prop-minute-fully-HN}
Let $[b]\in B(G)$ be basic. The generalized Kottwitz set $B(G,\kappa(b)-\mu^{\sharp},[\nu_{b}]-w_{0}\mu^{\diamond})$ is fully Hodge-Newton decomposable if and only if $\langle -w_{0}\mu^\diamond, \tilde{\omega}_{\alpha}\rangle +\{ \langle \xi^\diamond, \tilde{\omega}_\alpha\rangle \}\le 1$ for any $\alpha\in \Delta_0 $ where $\xi \in \langle \Phi\rangle^{\vee} \subset \langle \Phi^{\vee} \rangle_\Q$ is induced by the inner twist $G_{b,\breve{F}}\stackrel{\sim}{\to} G_{\breve{F}} \stackrel{\sim}{\to} G^{*}_{\breve{F}}$.
\end{prop}
\begin{proof}
    The generalized Kottwitz set $B(G,\kappa(b)-\mu^{\sharp},[\nu_{b}]-w_{0}\mu^{\diamond})$  is identified with the Kottwitz set $B(G_{b},\mu^{-1})$. Then we use the minute criterion for the Kottwitz set $B(G_{b},\mu^{-1})$.
\end{proof}

\begin{cor}\label{cor-fully-HN-decomp-centralizer}
   Let $[b]\in B(G)$ be basic. If the generalized Kottwitz set $B(G,\kappa(b)-\mu^{\sharp},[\nu_{b}]-w_{0}\mu^{\diamond})$ is fully Hodge-Newton decomposable, for any non-basic $[b'] \in B(G,\kappa(b)-\mu^{\sharp},[\nu_{b}]-w_{0}\mu^{\diamond})$, $(G,b',\delta)$ with $\delta=[\nu_b]-w_{0}\mu^{\diamond}$ is HN-decomposable for $M$ where $M$ is the centralizer of $[\nu_{b'}]$ in $G^*$.
\end{cor}
\begin{proof}
It follows from the proof of \cite[Proposition 4.12]{CFS}. We can assume $G$ is adjoint and hence $\nu_{b}=0$. Via the inner twist $G_{b}\stackrel{\sim}{\to} G \stackrel{\sim}{\to} G^*$, we can identify the Kottwitz set $B(G_{b},\mu^{-1})$ with a subset of $X_{*}(A)_{\Q}^+$:
   \begin{align*}
B (G_{b}, \mu^{-1}) = \big \{ v\in X_* (A)_\Q^+\ \big | -w_{0}\mu^{\diamond}- v \in\,  \langle \Phi_0^\vee \rangle _\Q\ \mathrm{and}\ \forall \alpha\in \Delta_0 \text{ s.t. } \langle v,\alpha\rangle \neq 0, \\  \langle -w_0\mu^\diamond -v  , \tilde{\omega}_\alpha\rangle \geq 0 
 \text{ and } \langle  -w_{0}\mu^{\diamond}  + \xi^{\diamond}-v,\tilde{\omega}_{\alpha}\rangle \in \Z \big \}.
 \end{align*}Let $v\in B(G_{b},\mu^{-1})$ be non-basic. If $\langle v, \alpha \rangle \neq 0$, then 
\begin{align*}
&
\langle -w_0 \mu^\diamond , \tilde{\omega}_{\alpha}\rangle + \{  \langle \xi^\diamond ,\tilde{\omega}_\alpha \rangle\} \\
=& 
\underbrace{\langle v ,\tilde{\omega}_\alpha\rangle }_{> 0}  + \underbrace{\underbrace{\langle - \xi^\diamond ,\tilde{\omega}_\alpha\rangle  + \{ \langle \xi^\diamond ,\tilde{\omega}_\alpha \rangle  \} }_{\in \Z}  + \underbrace{\langle -w_{0}\mu^{\diamond}-v + \xi^\diamond ,\tilde{\omega}_\alpha \rangle}_{\in \Z}}_{\geq 0\text{ thus }\in \mathbb{N}} \leq 1.
\end{align*}
Thus $\langle -w_{0}\mu^\diamond - v,\tilde{\omega}_\alpha\rangle = 0$. We thus have
\[
-w_0 \mu^\diamond -v  \in \langle \Phi_{0,M}^\vee \rangle_\Q
\]
where $\Delta_{0,M}= \Delta_0\setminus \{ \alpha\}$ for any $\alpha$ such that $\langle v,\alpha \rangle\neq 0$. Then $M$ can be the centralizer of $v$ such that \[-w_0 \mu^\diamond -v  \in \langle \Phi_{0,M}^\vee \rangle_\Q. \]
\end{proof}
\subsection{Hodge-Newton decomposable Newton strata}

Let $[b], [b'] \in B(G)$ and assume that the triple $(G,b',\delta)$ with $\delta =[\nu_b]-w_{0}\mu^{\diamond}$ is HN-decomposable and $\Gr_{G,\mu,b}^{[b']}\ne \emptyset$. In this subsection, we study the Newton stratum $\Gr_{G,\le \mu,b}^{[b']}$. 
\subsubsection*{Quasi-split case.}

First we assume $G$ is quasi-split. Let $M_{b'}$ be the centralizer of $[\nu_{b'}]$ and assume that $b'\in M_{b'}(\breve{F})$. By Lemma \ref{lem-HN-decomp}(3), there exist a strict standard Levi subgroup $M$ containing $w_0M_{b'}w_0^{-1}$ and a reduction $b'_M$ of $b'$ to $M$ such that $\tilde w_0\delta -[\nu_{b'_M}] \in \langle \Phi_{0,M}^\vee \rangle_{\Q} $. Let $P$ be the standard parabolic subgroup associated with $M$ and $b'_P$ be the image of $b'_{M}$ in $P(\breve{F})$. We also replace $b'$ by the image of $b'_{M}$ via the inclusion $M\subset G$. Then the $P$-bundle $\E_{b'_P}$ is the unique $P$-reduction of $\E_{b'}$ with Levi quotient isomorphic to $\E_{b'_M}$ and $\Aut (\E_{b'_P})=\Aut(\E_{b'})$ by Lemma \ref{lem-automorphism-P-bundle}.

Consider the decomposition of $\Gr_{G,\mu^{-1}}$ (on geometric points) with respect to $P$:
\[   \Gr_{G,\mu^{-1}} = \coprod_{\lambda \in S_{M}(\mu^{-1})} 
\Gr_{P,\lambda}^{\mu^{-1}} .  \]
\begin{lem}\label{lem-HN-newton-strata}
We have $\Gr_{G,\mu^{-1},b'}^{[b]} \subset \Gr_{P,\mu_{M}^{-1}}$, where $\mu_{M}^{-1}$ is the $M$-dominant representative of $-\mu$.

\end{lem}

\begin{proof}
Suppose $\Gr_{G, \mu^{-1}, b'}^{[b]}(C)\cap \Gr_{P,\lambda}^{\mu^{-1}}(C) \neq \emptyset$ for some $\lambda \in S_{M}(\mu^{-1})$. 
For any $y \in \Gr_{G, \mu^{-1}, b'}^{[b]}(C) \cap \Gr_{P,\lambda}^{\mu^{-1}}(C)$, by Lemma \ref{lem-parabolic-reduction}, we can get a $P$-reduction $\E_{b,P}$ of $\E_b$. Choose $[\tilde{b}_M ]  \in B(M) $  such that $\E_{\tilde{b}_M} \simeq \E_{b,P} \times^{P} M$. By Lemma \ref{lem-P-reduction-induby-modification-geopoint}, we have 
 \[ \kappa_{M} ([\tilde{b}_M ]) =\kappa_{M} ([b'_{M}])-(\lambda)^{\sharp_M} \in \pi_{1}(M)_{\Gamma} . \]
Also from Lemma \ref{lem-HN-decomp}(3), we have \begin{align*}
        \kappa_{M}( [b'_M ])\otimes 1 + (\mu)^{\sharp_M}\otimes 1 =\Av_{M}(w_{0}[\nu_{b}]) \,\, \text{in}\,\, \pi_{1}(M)_{\Gamma}\otimes \Q
    \end{align*}
Then we know \[  \kappa_{M} ([\tilde{b}_M ]) \otimes 1 =\Av_{M}(w_{0}[\nu_b]) -\mu^{\sharp_M}\otimes 1-\lambda^{\sharp_M} \otimes 1  \quad   \text{in} \,\, \pi_{1} (M)_{\Gamma} \otimes \Q \subset X_{*}(A_{M})_{\Q} \]So the slope vector of the $P$-reduction $\E_{b,P}$ of $\E_b$ is $v(\E_{b,P})=-\Av_{M}(w_{0}[\nu_{b}]) +\mu^{\sharp_M}\otimes 1 + \lambda^{\sharp_M} \otimes 1$. By the maximality of the Harder-Narasimhan reduction of $\E_b$, we know 
 \[ v(\E_{b,P})= -\Av_{M}(w_{0}[\nu_b]) +\mu^{\sharp_M}\otimes 1 + (\lambda)^{\sharp_M} \otimes 1 \le \nu_{\E_b}=-w_{0}[\nu_b] \]
 Then \[\mu^{\sharp_M}\otimes 1 + \lambda^{\sharp_M}\otimes 1 \le -w_{0}[\nu_{b}]+\Av_{M}(w_{0}[\nu_{b}]) .\]
 Since $-w_{0}[\nu_{b}]+\Av_{M}(w_{0}[\nu_{b}]) \in \langle \Phi_{0,M}^{\vee}\rangle_{\Q} $, we have \[ \mu^{\sharp_M}\otimes 1 + \lambda^{\sharp_M} \otimes 1 \le 0\quad \text{in}\,\,  \pi_{1}(M)_{\Gamma, \Q}, \]
 as $\lambda \in S_{M}(\mu^{-1}) \subset \Sigma(\mu^{-1})_{M-dom}$, we have $\lambda +\mu \ge 0$ and hence $\mu^{\sharp_M}\otimes 1 =-\lambda^{\sharp_M} \otimes 1$.
  Moreover, the injectivity of $\pi_{1}(M)_{\Gamma, tor} \to \pi_{1}(G)_{\Gamma,tor}$(cf. \cite[Lemma 1.8]{Ch}) shows that $\mu^{\sharp_M}=-\lambda^{\sharp_M}$ on $\pi_{1}(M)_{\Gamma}$. From $\lambda+\mu \ge 0$ we have \[\lambda + \mu =\sum_{\alpha\in \Delta_G } n_{\alpha}\alpha^{\vee}\]with $n_{\alpha}\ge 0$ for all $\alpha\in \Delta_G$. If $n_{\beta} \ne 0$ for some $\beta \in \Delta_{G}\backslash \Delta_{M}$, $\mu + \lambda \ne 0$ on $\pi_{1}(M)_{\Gamma}$ since $M$ is a Levi subgroup of $G$ over $F$. Then $\lambda=-\mu $ on $\pi_{1}(M)$.
By Lemma \ref{lem-S_Mmu-set}, we know $\lambda=\mu_{M}^{-1}$. 
\end{proof}

We also need the following fact from \cite[Lemma 6.4]{CFS}.
\begin{lem}\label{lem_reduction two parabolic}Let $\E$ be a $G$-bundle and let $P'\subseteq P$ be a standard parabolic subgroup of $G$ contained in $P$. There is a bijection between
\begin{itemize}
\item reductions $\E_{P'}$ of $\E$ to $P'$,
\item reductions $\E_P$ to $P$ together with a reduction $(\E_P\times^P M)_{M\cap P'}$ of $\E_P\times^P M$ to $M\cap P'$.
\end{itemize}
    Moreover, this bijection identifies $\E_{P'}\times^{P'}M'$ and $(\E_P\times^P M)_{M\cap P'}\times^{M\cap P'}M'$, where $M'$ is the Levi quotient of $P'$.
\end{lem}

 Then we can prove the following result.

\begin{lem}\label{lem-HN-decomp-HN-reducible}
Let $[b], [b'] \in B(G)$ and assume that the triple $(G,b',\delta)$ with $\delta =[\nu_b]-w_{0}\mu^{\diamond}$ is HN-decomposable and 
$\Gr_{G,\mu,b}^{[b']}\ne \emptyset$. Then there exists a proper Levi subgroup $M$ containing the  centralizer of $w_{0}[\nu_{b'}]$, together with reductions $b_{M}$ and $b'_{M}$ of $b$ and $b'$, respectively, such that
$\Gr_{M,\mu,b_M}^{[b'_M]}\ne \emptyset $, $\nu_{b'_{M}}$ and $\nu_{b_M}$ are $G$-antidominant.

\end{lem}

\begin{proof}
It suffices to show that the $P$-reduction $\E_{b,P}$ appearing in the proof of Lemma \ref{lem-HN-newton-strata} is split.
    Choose $[\tilde{b}_M ]  \in B(M) $  such that $\E_{\tilde{b}_M} \simeq \E_{b,P} \times^{P} M$. From Lemma \ref{lem-HN-newton-strata} above, we have 
\begin{equation}\label{eqn-kappa_M}
    \kappa_{M} ([\tilde{b}_M ]) =\kappa_{M} ([b'_{M}])+(\mu)^{\sharp_M} \in \pi_{1}(M)_{\Gamma} .
\end{equation}
 Let $(\E_{\tilde{b}_M} )_{P'_M}$ be the Harder-Narasimhan reduction of $\E_{\tilde{b}_M}$ to a standard parabolic subgroup $P'_M$ of $M$. We write $P'=P'_M\cdot U_{P}$, where $U_P$ denotes the unipotent radical of $P$. Then $P'$ is a standard parabolic subgroup of $G$ with $P'\cap M=P'_M$. Let $M'$ be the Levi factor of $P'_M$. From \cite[Proposition 5.16]{F}, 
\[\nu_{(\E_{\tilde{b}_M})_{P'_M}\times^{P'_M}M'}=\nu_{\E_{\tilde{b}_M}}\in X_*(A)_{\Q}.\] By Lemma \ref{lem_reduction two parabolic}, $(\E_{\tilde{b}_M})_{P'_M}$ corresponds to a reduction $(\E_{b})_{P'}$ of $\E_{b}$ to $P'$ with slope vector $v((\E_{b})_{P'})=\nu_{\E_{\tilde{b}_M}}$. Then $\nu_{\E_{\tilde{b}_M}} \le \nu_{\E_b}$ by \cite[Theorem 4.5.1]{Schie}. From formula (\ref{eqn-kappa_M}), we have $\Av_{M}(\nu_{\E_{\tilde{b}_M}})=\Av_{M}(\nu_{\E_b})$ and then \[ \nu_{\E_{\tilde{b}_M}} \le_{M} \nu_{\E_b}\]which implies that $\nu_{\E_{\tilde{b}_M}}$ is $G$-dominant. Let $[\tilde{b}_{G}] \in B(G)$ be the image of $[\tilde{b}_{M}]$  via the map $B(M) \to B(G)$. Then by \cite[Corollary 2.9]{Ch}, we have $\nu_{\E_b} \le \nu_{\E_{\tilde{b}_G}}$. Also $\nu_{\E_{\tilde{b}_M}}$ is $G$-dominant, we  have $\nu_{\E_{b}}=\nu_{\E_{\tilde{b}_G}}$, then we have $[\tilde{b}_{G}]=[b]$ using the injectivity of
\[  (\nu,\kappa_{G})\colon B(G) \to \N(G)\times \pi_{1}(G)_{\Gamma}. \]\end{proof}

\begin{lem}\label{lem-reduction}
    
    \begin{enumerate}
        \item \label{lem-reduction-Kottset}
        Let $[b_{M,1}], [b_{M,2}]\in B(M)$ both map to $[b]\in B(G)$. Suppose that  $\kappa_{M}([b_{M,1}])\otimes 1 =\kappa_{M}([b_{M,2}])\otimes 1 =\Av_{M}(w_{0}[\nu_{b}])$. Then $[b_{M,1}]=[b_{M,2}] \in B(M)$.

        \item\label{lem-basic-reduction} Suppose that $[b]\in B(G)$ is basic. A parabolic subgroup can transfer to $G_{b}$ if and only if $b$ admits a reduction to this parabolic subgroup.
         
    \end{enumerate}
    
\end{lem}

\begin{proof}
    \begin{enumerate}
        \item From the proof of Lemma \ref{lem-HN-decomp-HN-reducible}, we know $[\nu_{b_{M,1}}]=[\nu_{b_{M,2}}]$.  Then we only need to prove $\kappa_{M}([b_{M,1} ] )=\kappa_{M}([b_{M,2} ])$. 
    Let $\delta=\kappa_{M}([b_{M,1} ] )-\kappa_{M}([b_{M,2} ])$, and then we have $\delta \in \pi_{1}(M)_{\Gamma,tor}$. Moreover $\delta $ maps to zero via $\pi_{1}(M)_{\Gamma,tor} \to \pi_{1}(G)_{\Gamma,tor}$ and is therefore zero by \cite[Lemma 1.8]{Ch}. 
    \item It follows from \cite[Page 259]{CFS}.
    \end{enumerate}
\end{proof}

Let $M,b'_{M}, b_{M}$ be as in Lemma \ref{lem-HN-decomp-HN-reducible}. From Lemma \ref{lem-reduction} (\ref{lem-reduction-Kottset}), $[b_{M}]\in B(M)$ is unique which maps to $[b]$ and $\Gr_{M,\mu,b_{M}}^{[b'_{M}]}\ne \emptyset$.
Let $b_P, b'_P$ and  $b,b'$ denote their images in $P(\breve{F})$ and $G(\breve{F})$, respectively. For $S\in \AffPerf_{k}$, we write $\E_{b}$(resp. $\E_{b_P}$, $\E_{b_M}$) for the associated $G$-bundle (resp. $P$-bundle, $M$-bundle) on the Fargues-Fontaine curve $X_{S}^{\alg}$. Let $\tilde{P}_{b}:=\Aut(\E_{b_P})$. From Lemma \ref{lem-automorphism-P-bundle}, we have an exact sequence of $v$-sheaves:
\[1\to \tilde{G}_{b}^{>0} \to \tilde{P}_{b} \to  \underline{P_{b}(F)} \to 1. \]where $P_{b} \subset G_{b}$ is a parabolic subgroup over $F$. Then we have a natural injection:
\[\Gr_{M, \le_{M} \mu,b_{M}}^{[b'_{M}]} \subset \Gr_{G,\le \mu,b}^{[b']}. \]

Now we state the main result of this subsection.
\begin{prop}\label{prop-para-induction-gra-quasi-split}
Assume that $G$ is quasi-split. Let $[b], [b'] \in B(G)$, 
and set $\delta=[\nu_{b}]-w_{0}\mu^\diamond$. Suppose that the triple $(G,b',\delta)$ is HN-decomposable and that $\Gr_{G,\mu,b}^{[b']} \ne \emptyset$. Keep the notations in Lemma \ref{lem-HN-decomp-HN-reducible}. Then  the natural injection $\Gr_{M, \le_{M} \mu,b_{M}}^{[b'_{M}]} \subset \Gr_{G,\le \mu,b}^{[b']}$ is a closed immersion. Its image is stable under $\tilde{P}_{b}$, and the action map induces a $\underline{G_{b}(F)}$-equivariant isomorphism:
\[\Gr_{M,\le_{M} \mu,b_{M}}^{[b'_{M}]} \times^{\underline{P_{b}(F)}}\underline{G_{b}(F)}\simeq \Gr_{G,\le \mu,b}^{[b']} . \]

\end{prop}

\begin{proof}
For the first statement, we need to prove there exists a Cartesian diagram:
 \begin{equation}\label{eq-G-Grassmaniann-Levi}
\begin{tikzcd}
   \Gr_{M,\le_M\mu,b_M}^{[b'_M]} 
        \arrow[r] \arrow[d]
    & \Gr_{G,\le\mu,b}^{[b']}
        \arrow[d] \\
    \Gr_{M,\le_M \mu}
        \arrow[r]
    & \Gr_{G,\le\mu}
\end{tikzcd}
\end{equation}
Let $[\tilde{b}'_{M}] \in B(M)$ such that $\Gr_{M,\le_M\mu,b_M}^{[\tilde{b}'_M]}\ne \emptyset $ and $\E_{\tilde{b}'_M}\times^{M} G \simeq \E_{b'}$. It suffices to show that $[\tilde{b}'_{M}]=[b'_{M}]\in B(M)$. From $\Gr_{M,\le_M\mu,b_M}^{[\tilde{b}'_M]}\ne \emptyset $,  we have 
\begin{align*}
    \kappa_{M}( [\tilde{b}'_{M}])\otimes 1&=\kappa_{M}([b_{M}])\otimes 1-\mu^{\sharp_M}\otimes 1 \\ &=\kappa_{M}([b'_{M}])\otimes 1 \\ &= \Av_{M}(w_{0}[\nu_{b'}]).
\end{align*}
where the last equality follows from the choice of $b'_{M}$. Then by Lemma \ref{lem-reduction}, we have $[\tilde{b}'_{M}]=[b'_{M}]\in B(M)$ and hence $\Gr_{M, \le_{M} \mu,b_{M}}^{[b'_{M}]} \subset \Gr_{G,\le \mu,b}^{[b']}$ is a closed immersion. 

For the last two statements, we define \[ \Gr_{P, \le_{M} \mu,b_P}^{[b_{M}']}:=\pr^{-1} (\Gr_{M,\le_{M}\mu,b_M}^{[b'_M]} ) \]
where $\pr: \Gr_{P,\le_{M} \mu} \to \Gr_{M,\le_{M} \mu}$. As every $M$-dominant cocharacter $\mu' $ such that $\mu' \le_{M} \mu$ is $G$-dominant, $\pr $ is an isomorphism by Proposition \ref{prop-pro-mv-intersection}(\ref{prop-pro-mv-intersection-closed}). Then the image of  $\Gr_{M, \le_{M} \mu,b_{M}}^{[b'_{M}]} \subset \Gr_{G, \le \mu,b}^{[b']}$ is $\Gr_{P, \le_{M} \mu,b_P}^{[b_{M}']}$. From Proposition \ref{prop-moduli-descrip-Grassmannina}, the action of $\tilde{P}_{b}$ on $\Gr_{G,\le \mu,b}^{[b']}$
stabilizes the image of $\Gr_{M,  \le_{M}\mu,b_{M}}^{[b'_{M}]} \subset \Gr_{G, \le \mu,b}^{[b']}$. Moreover, from Lemma \ref{lem-automorphism-P-bundle}, we have:
\[ \Gr_{P, \le_{M} \mu,b_P}^{[b_{M}']} \simeq \Gr_{P, \le_{M} \mu,b_P}^{[b_{P}']}  .  \]
Let $S=\Spa (R,R^{+})\in \AffPerf_{k/\Spd \breve{E}}$. It suffices to prove that the map
\begin{align*}
   \Gr_{P, \le_{M} \mu,b_P}^{[b_{P}']} \times^{\tilde{P}_{b}} \, \tilde{G}_{b} &\to \Gr_{G,\le \mu,b}^{[b']} \\
     ([f_{P}],g) & \mapsto  [(f_{P}\times^{P} G)\circ g]
\end{align*}
is an isomorphism since $\underline{G_{b}(F)}/\underline{P_{b}(F)}\simeq \tilde{G}_{b}/\tilde{P}_{b}$ from  the structure of $\tilde{G}_{b}$ and $\tilde{P}_{b}$. 

And we verify the isomorphism pro-\'etale locally on $S$. Let $(\E, f)\colon S\to  \Gr_{G,\le\mu,b}^{[b']}$  be a point where $f$ is a modification of $G$-bundles $f\colon  \E_{b}\dashr \E$ over $X_{S}^{\alg}$ and $\E \simeq \E_{b'}$ after a pro-\'etale cover of $S$. We still write $S$ for this pro-\'etale cover and then $(\E, f)=(\E_{b'}, f)$. If $(\E_{b'}, f) \in \mathrm{Im}(\Gr_{P, \le_{M}\mu,b_P}^{[b_{P}']}(S) \to \Gr_{G,\le \mu,b}^{[b']}(S))$, by Lemma \ref{lem-automorphism-P-bundle}, then we have a modification  of $P$-bundles $f_{P}\colon \E_{b_{P}} \dashrightarrow \E_{b'_P}$ such that $f_{P}\times^{P} G =f$. For injectivity, suppose that $ (\E_{b'}, f)\cdot g$ still lies in the image of $\Gr_{P,\le_{M} \mu,b_P}^{[b_{M}']}(S) \to \Gr_{G,\le \mu,b}^{[b']}(S)$. Then there exists a modification  of $P$-bundles $f_{P}'\colon \E_{b_{P}} \dashrightarrow \E_{b'_P}$ such that \[[ f_{P}' \times^{P} G ] = [(f_{P}\times^{P} G) \circ g] .  \]As $\Aut(\E_{b'})=\Aut(\E_{b'_P})$, we have $g\in \tilde{P}_{b}(S)$, which proves injectivity.

For surjectivity, we write $I_{G}$ for the set of $G$-dominant cocharacters $\mu' \le \mu $ such that $\Gr_{G,\mu',b}^{[b']} \ne \emptyset$ and $I_{M} $ for the set of $M$-dominant cocharacters $\mu' \le_{M} \mu $ such that $\Gr_{M,\mu',b_{M}}^{[b'_{M}]} \ne \emptyset$. For any $\mu' \in I_{G}$, from Proposition \ref{Prop-prop-Newton-strata}(1)
and Lemma \ref{lem-HN-decomp2}, the triple  $(G,b',\delta')$ with $\delta'=[\nu_{b}]-w_{0}\mu'^{\diamond}$ is still HN-decomposable. We can choose the same Levi-subgroup $M$ and reductions $b_{M}$ and $b'_{M}$ of $b$ and $b'$, respectively by Lemma \ref{lem-HN-decomp-HN-reducible}. Also every $M$-dominant cocharacter $\lambda \le_{M} \mu$ is also $G$-dominant and then we can get a bijection from $I_{G}$ to $I_{M}$. Then we have:
\[ \Gr_{G,\le \mu^{-1},b'}^{[b]} \subset \Gr_{P,\le_{M} \mu_{M}^{-1}} . \]
Then there exists a modification of $P$-bundles $\tilde{f}_{P}^{-1}\colon \E_{b'_P } \dashr \E_{P }$  over $X_{S}^{\alg}$ of type bounded by $\mu^{-1}_{M}$ and $g_1 \in \tilde{G}_{b}(S)$ such that \[\tilde{f}_{P}^{-1} \times^{P} G =  g^{-1}_{1} \circ f^{-1}   \] After taking the dual modification, we have \[ \tilde{f}_{P} \times^{P} G = f \circ g_{1} .   \]
And $\E_{P} \times^{P} M 
$ is isomorphic to $\E_{b_M }$  geometric pointwisely by the proof of Lemma \ref{lem-HN-decomp-HN-reducible}, then $\E_{P}  \simeq \E_{b_{P}}$ as $P$-bundles after a pro-\'etale cover of $S$ by Lemma \ref{lem-automorphism-P-bundle}. We continue to write $S$ for this pro-\'etale cover. Indeed, there exists  $g_2 \in \tilde{G}_{b}(S)$ such that $g_{2} (\E_{b_P}) = \E_{P }$ in $\E_{b}$. Then we get  a modification of $P$-bundles $f_{P}'\colon \E_{b_P} \dashrightarrow \E_{b'_P}$ such that
\[  f_{P}'\times^{P} G=f\circ g_{1}g_{2}.\] 
Now we check the type of modification of $f'_{P}$. Let $x\colon \Spa(C,C^{+})\to S$ be a geometric point, and let $\lambda_{x} \in X_{*}(T)_{M-dom}^{+}$ be the type of  modification $x^{*}f_{P}'$. Then $\lambda_{x}^{\sharp_M}=\kappa_{M}([b_{M}])-\kappa_{M}([b_{M}'])=\mu^{\sharp_M}$. As $\lambda_{x} \le \mu$ and $M$ is a Levi subgroup over $F$, we can deduce that  $\lambda_{x} \le_{M} \mu$. Then $\lambda_{x}$ is $G$-dominant and so
$ [f_{P}'\times^{P} G]$ lies in the image of $\Gr_{P,\le_{M} \mu,b_P}^{[b'_M]}(S) \to \Gr_{G,\le \mu,b}^{[b']}(S)$, which proves surjectivity. 

\end{proof}

\begin{rmk}\label{rmk-HN-reducible-vs-HN-decomposable}
In \cite[$\S$4]{GI}, when $[b]$ is basic, under the HN-reducible condition, they get a closed subspace $\mathcal{C}_{b,b'}^{\mu}$ of $\Gr_{G,\mu,b}^{[b']}$ consisting of those modifications which are compatible with the $P$-reductions $\E_{b'_P}$ and $\E_{b_P}$ using filtered fiber functors and prove that there exists an isomorphism: 
    \[\mathcal{C}_{b,b'}^{\mu}\times^{\underline{P_{b}(F)}}\underline{G_{b}(F)}  \simeq \Gr_{G,\mu,b}^{[b']} \]based on Hansen’s results \cite[Theorem 3.1]{Han1}. In fact, from our proof of Proposition \ref{prop-para-induction-gra-quasi-split}, we know $\mathcal{C}_{b,b'}^{\mu}$ is actually the image of the inclusion $\Gr_{M,\mu,b_M}^{[b'_{M}]} \hookrightarrow \Gr_{G,\mu,b}^{[b']}$.  
\end{rmk}

\begin{rmk}
Consider the map $\Gr_{M,\le_{M} \mu_{M}^{-1}, b_{M}'}^{[b_{M}]} \hookrightarrow \Gr_{G,\le \mu^{-1} , b'}^{[b]}$ induced by the inclusion $M\subset G$, we can use similar methods to prove  this inclusion admits a canonical retraction and the  natural action map:
\[\Gr_{M,\le_{M} \mu_{M}^{-1} ,b'_{M}}^{[b_{M}]} \times_{\Spd \breve{E}} \tilde{G}_{b',U}^{>0} \to \Gr_{G,\le \mu^{-1},b'}^{[b]} \]is surjective where $\tilde{G}_{b',U}^{>0}$ is defined in \ref{eq:tilde-G-positive}(cf. Proposition \ref{prop-parabolic-induction-shtuka-qsplit}). In particular, if $[b]=[1]$,  $\mu$ is minuscule and $G=\mathrm{GL}_n$, this is \cite[Theorem 1.4]{Han1}. 
\end{rmk}

\subsubsection*{Non quasi-split case}

For a non quasi-split group $G$, from the compatibility of Newton stratification with inner forms and ad-isomorphisms, we can show that the non-basic Newton stratum  $\Gr_{G,\le \mu,b}^{[b']} $ is a parabolic induction.

\begin{cor}\label{coro-HN-decomp-Grassmannian-general}
 Let $[b], [b']\in B(G)$ and $\Gr_{G,\mu,b}^{[b']}\ne \emptyset$. If the triple $(G,b',\delta)$ with $\delta=[\nu_{b}]-w_{0}\mu^\diamond$ is HN-decomposable, the non-basic Newton stratum  $\Gr_{G,\le \mu,b}^{[b']} $ is a parabolic induction.
\end{cor}

\begin{proof}
    It follows from Lemma \ref{lem-Bdr-affine-adjoint}, $\S$\ref{subsubsec-inner} and Proposition \ref{prop-para-induction-gra-quasi-split}.
\end{proof}

For a non-quasi-split group $G$, for $[b],[b']\in B(G)$ and $\Gr_{G,\mu,b}^{[b']}\ne \emptyset$, we can't find a proper Levi subgroup $M$ of $G$ and reductions $b_{M},b'_{M}$ such that $\Gr_{M,\mu,b_{M}}^{[b'_{M}]}\ne \emptyset$ as in Lemma \ref{lem-HN-decomp-HN-reducible} in general. Here is an example. 

\begin{example}\label{example-non-quasi-split}
    Let $G=\mathrm{PGL}_1(D_{1/3})$ where $D_{1/3}$ is the central division algebra over $F$ with Hasse invariant $1/3$. The quasi-split inner form of $G$ is $\mathrm{PGL}_3$. Then
$\pi_1(G)_\Gamma \simeq \mathbb Z/3\mathbb Z$.
Take $\mu=[(1,1,0)]$, and choose
$[b]\in B(G)_{\mathrm{basic}}$ and $[b']\in B(G)$ satisfying \[ \kappa_G([b])=2,\qquad [\nu_{b'}]=[(1,0,0)],\qquad \kappa_G([b'])=0. \] The triple $(G,b',-w_{0}\mu^{\diamond})$ is Hodge-Newton decomposable, but we cannot find a proper Levi subgroup $M$ of $G$ since $G$ admits no proper Levi subgroup. 

\end{example}

But when $[b]$ satisfies certain conditions, we can find such a Levi subgroup and reductions.

\begin{prop}\label{prop-find-levi}
    Let $[b],[b']\in B(G)$ and suppose that
$\Gr_{G,\mu,b}^{[b']}\ne\emptyset$.
Set $\delta=[\nu_b]-w_0\mu^\diamond$.
Let $M^*$ be a proper standard Levi subgroup of $G^*$
such that the triple $(G,b',\delta)$ is HN-decomposable
for $w_0M^*w_0^{-1}$.  Suppose that there exists $[\tilde{b}_{M^*}]\in B(M^*)$
such that
\[
  \kappa_{M^*}([\tilde{b}_{M^*}])\otimes 1
  =\Av_{M^*}(w_0[\nu_b])
\]
and the image of $\kappa_{M^*}([\tilde{b}_{M^*}])$
in $\pi_1(G^*)_\Gamma$ is $\kappa_G([b])$. Then $M^*$ transfers to a proper Levi subgroup $M$ of $G$, and $b$ and $b'$ admit reductions $b_M$ and $b'_M$ to $M$, respectively, as in Lemma \ref{lem-HN-decomp-HN-reducible}. In particular, when $[b]=1$, we can take
$[\tilde{b}_{M^*}]=1$.
\end{prop}

\begin{proof}
    First suppose that $G$ is adjoint. Then $G^{*}\simeq G_{b_{0}}$ for some basic $[b_{0}]\in B(G)$. Let $[b^{*}], [b'^*]\in B(G^{*})$ be the images of $[b], [b']$ via the natural bijection $B(G)\simeq B(G^{*})$. From the assumption, we can find reductions $b_{M^*}^*, b_{M^*}'^*$ of $b^*, b'^*$ satisfying the conditions in Lemma \ref{lem-HN-decomp-HN-reducible}. Let $\varepsilon_{M^*}=\kappa_{M^*}([\tilde{b}_{M^*}])-\mu^{\sharp_{M^*}}-\kappa_{M^*}([b'^*_{M^*}])$. 
Then $\varepsilon_{M^*} \in \pi_{1}(M^*)_{\Gamma,tor}$ and it maps to $\kappa_{G}([b_{0}])$. Then $M^*$ transfers to a proper Levi subgroup of $G$ by Lemma \ref{lem-reduction}(\ref{lem-basic-reduction}). Then we can find the reductions $b_{M}$ and $b'_{M}$ as in Lemma \ref{lem-HN-decomp-HN-reducible}. In the non-adjoint case, the existence of reductions $b'_{M}, b_{M}$ of $b',b$ to $M$
follows from Lemma \ref{lem-reduction-adjoint} and Lemma \ref{lem-Bdr-affine-adjoint}.

\end{proof}

\begin{lem}\label{lem-reduction-adjoint}Let $f\colon G\to G'$ be an ad-isomorphism over $F$, and let $M\subset G$ and $M'\subset G'$ be proper Levi subgroups corresponding via $f$. Let $b\in G(\breve{F})$ and $b'=f(b)\in G'(\breve{F})$.
Then the natural map between equivalence classes of reductions
\[
\begin{gathered}
    \{\text{reductions of }b\text{ to }M\}
    \longrightarrow
    \{\text{reductions of }b' \text{ to }M'\} \\
    (b_{M},g)\longmapsto (b'_{M'}, g')
\end{gathered}
\]
is a bijection. 
\end{lem}

\begin{proof}
Injectivity can be checked directly. For surjectivity, it follows from the
equality $M'(\breve{F})f(G(\breve{F}))=G'(\breve{F})$ since $f$ is an ad-isomorphism over $F$. 
\end{proof}

\subsection{Shtuka analogue of Boyer's trick }
In this subsection, we prove the moduli space of  $p$-adic Shtukas with infinite level structure is a parabolic induction under Hodge-Newton decomposable conditions.

Let $[b], [b'] \in B(G)$ and $\Gr_{G,\mu,b}^{[b']}\ne \emptyset$. We assume that $G$ is quasi-split and the triple $(G, b',\delta)$ with $\delta=[\nu_{b}]-w_{0}\mu^{\diamond}$ is HN-decomposable. By Lemma \ref{lem-HN-decomp-HN-reducible}, there exists  a proper standard Levi subgroup $M$ of $G$ and reductions $b_{M}$ and $b'_{M}$  of $b$ and  $b'$, respectively, such that $\nu_{b'_M}$ and $\nu_{b_M}$ are $G$-antidominant, $M$ contains the centralizer of $\nu_{b'_M}$ in $G$ and $\Gr_{M,\mu,b_{M}}^{[b'_{M}]} \ne \emptyset$. Let $P=MB$ be a standard parabolic subgroup and $b_{P}, b'_{P} $ be the images of $b_{M}$ and $b'_{M}$ via the inclusion $M\subset P$. In particular, $\Aut(\E_{b'_P})=\Aut(\E_{b'})=\tilde{G}_{b'}$. Then we have a $\tilde{G}_{b'}$-equivariant map: 
\[   \Sht(P,b_{P},b_{P}',\mu)_{\infty} \to \Sht(G,b,b',\mu)_{\infty}.  \]
\begin{lem}\label{lem-moduli-P-shtuka-G-shtuka}
    There is a Cartesian diagram:
    \begin{equation}\label{eq:sht-gr-diagram}
\begin{tikzcd}
    \Sht(P,b_P,b'_P,\mu)_{\infty}
        \arrow[r] \arrow[d]
    & \Sht(G,b,b',\mu)_{\infty}
        \arrow[d,"\pi_1"] \\
    \Gr_{M,\le_M\mu,b_M}^{[b'_M]}
        \arrow[r]
    & \Gr_{G,\le\mu,b}^{[b']}
\end{tikzcd}
\end{equation}In particular, $\Sht(P,b_{P},b_{P}',\mu)_{\infty} \to \Sht(G,b,b',\mu)_{\infty}$ is a closed immersion.
\end{lem}

\begin{proof}
    As $\Gr_{P,\le_{M} \mu, b_{P}}^{[b'_P]} \simeq \Gr_{M,\le_M\mu,b_M}^{[b'_M]} $, the diagram above is Cartesian since the two period maps $ \Sht(P,b_P,b'_P,\mu)_{\infty} \to \Gr_{P,\le_{M} \mu, b_{P}}^{[b'_P]} $ and $\Sht(G,b,b',\mu)_{\infty} \to \Gr_{G,\le\mu,b}^{[b']}$ are both $\tilde{G}_{b'}$-torsors.  Then  $\Sht(P,b_{P},b_{P}',\mu)_{\infty} \subset \Sht(G,b,b',\mu)_{\infty}$ is a closed immersion since base change of a closed immersion is still a closed immersion.
\end{proof}

Let $U=R_{u}P$. For $S\in \AffPerf_k$, we consider $X_{S}^{\alg}$-group schemes
\[\mathcal{Q}_{b'_{M},S}:=\E_{b'_M} \times^M P \]and 
\[R_{u}\mathcal{Q}_{b'_{M},S}:=\E_{b'_M} \times^M U, \]where $M$ acts on $U$ and $P$ by conjugation. By Lemma \ref{lem-automorphism-P-bundle}, we have $\tilde{G}_{b'}(S)=\mathcal{Q}_{b'_{M},S}(X_{S}^{\alg})$ for $S\in \AffPerf_{k}$.
We also put
\begin{equation}\label{eq:tilde-G-positive}
  \tilde{G}_{b',U}^{>0}(S)
  = R_u\mathcal{Q}_{b'_M,S}(X_S^{\alg})
\end{equation}for $S\in \AffPerf_k$.
It is a subgroup diamond of $\tilde{G}_{b'}^{>0}$  and we have a short exact sequence of $v$-sheaves:
\begin{equation}\label{exact:tilde-G-positive}
 1\to \tilde{G}_{b', U}^{>0} \to \tilde{G}_{b'} \to \tilde{M}_{b'_M} \to 1.
\end{equation}
We can deduce the following proposition.
\begin{prop}\label{prop-parabolic-induction-shtuka-qsplit}
    Assume $G$ is quasi-split. Let $[b], [b']\in B(G)$. Assume that  the triple $(G,b',\delta)$ with $\delta=[\nu_b]-w_{0}\mu^{\diamond}$ is HN-decomposable and $\Gr_{G,\mu,b}^{[b']}\ne \emptyset$. The local Shtuka space $\Sht (G,b,b',\mu)_{\infty}$ admits such an isomorphism:
     \[ \Sht (G,b,b',\mu)_{\infty} \simeq \Sht(P,b_{P},b_{P}',\mu)_{\infty} \times^{\underline{P_{b}(F)}}\underline{G_{b}(F)}\]where $P_{b}$ is a parabolic subgroup of $G_b$ over $F$. And $\Sht(P,b_{P},b_{P}',\mu)_{\infty} $ admits an isomorphism:
     \[ \Sht(P,b_{P},b_{P}',\mu)_{\infty} \simeq \Sht(M,b_{M},b_{M}',\mu)_{\infty} \times  \tilde{G}_{b', U}^{>0} \]
\end{prop}
\begin{proof}
   The first isomorphism follows from Proposition \ref{prop-para-induction-gra-quasi-split} and the Cartesian diagram \eqref{eq:sht-gr-diagram}. For the second isomorphism, it follows from the fact that the natural morphism \[\Sht(P,b_P,b_{P}',\mu)_{\infty} \to \Sht(M,b_M,b_{M}',\mu)_{\infty}\] is a $\tilde{G}_{b',U}^{>0}$-torsor by  (\ref{exact:tilde-G-positive}) and admits a section $\Sht(M,b_M,b_{M}',\mu)_{\infty}\to \Sht(P,b_P,b_{P}',\mu)_{\infty}$. \end{proof}

\begin{rmk}
When $\mu$ is minuscule, $G=\mathrm{GL}_{n}$, this was obtained by \cite[Proposition 5.1]{Ngu}. There are two special cases.
\begin{enumerate}
    \item If $M$ contains the centralizer of $\nu_{\E_b}$, then $P_{b}=G_{b}$ and we have an isomorphism: \[ \Sht(P,b_{P},b_{P}',\mu)_{\infty} =\Sht(G,b,b',\mu)_{\infty}.\]
    \item  Suppose that $[b]$ is basic. For the open subspace $\mathring{\Sht}(G,b,b',\mu)_{\infty}$, the two isomorphisms
    in Proposition \ref{prop-parabolic-induction-shtuka-qsplit} were  obtained by Hansen
    \cite[Theorems 1.6 and 1.7]{Han1}
    in the case where $G=\mathrm{GL}_n$,
    and by Gaisin and Imai
    \cite[Corollary 4.14 and Proposition 4.24]{GI}  for general quasi-split groups \footnote{Gaisin and Imai choose $M$ to contain the centralizer of
$[\nu_{b'}]$ and take $P=MB^{-}$.}. 
\end{enumerate}
\end{rmk}

\section{Applications}\label{sec:App}

\subsection{Harris--Viehmann conjecture}\label{section-HV-conj}

\subsubsection{Highest weight theory and Geometric Satake}                                                                          
In this subsection, we recall the construction of highest weight representations following \cite{Jan}.

Let $\Lambda \in \{\Flbar, \bar{\mathbb{Z}}_{\ell}, \Qlbar\}$ and $G$ be a split connected reductive group over $\Lambda$ with a fixed Borel pair $(T,B)$. Let $B^{-}$ be the opposite Borel subgroup. For $\mu \in X^{*}(T)^{+}$, we regard $\mu$ as a $B^{-}$-module via the projection $B^{-}\to T$. Let $V^{\mu}_{G}:=\ind_{B^-}^{G} \mu$ and we define $V_{\mu,G}:=(V^{\mu}_{G})^{*,\sigma}$ where $(-)^*$ denotes the dual representation and $\sigma$ denotes the Chevalley involution.  There is a natural map $V_{\mu,G}\to V^{\mu}_{G}$ and we denote the image by $r_{\mu,G}'$ which is projective over $\Lambda$. Then $r'_{\mu, G}$ is the highest weight representation associated with $\mu$. 

\begin{prop}[{\cite[II.2.11, B.9--B.10]{Jan},\cite[Corollary 6.4]{Mat00}}]\label{prop-highest-rep-restrictolevi} 
  Let $M\subset G $ be a standard Levi subgroup, and let $r_{\mu,G}'$ be the representation of $G$ of highest weight $\mu$. The restriction to $M$ admits a filtration with graded pieces isomorphic to $r_{\lambda_i,M}'$, where $\lambda_i\in X^*(T)^+_M$. Moreover, if $\lambda_{i}\le_M\mu $(resp. $w_{0}\mu\le_{M} \lambda_{i}$), then $\lambda_{i}=\mu$(resp. $\lambda_{i}=\tilde{w}_{0}\mu$).

\end{prop}

\begin{proof}
   For the first assertion, when $\Lambda \in \{\bar{\Q}_{\ell}, \bar{\F}_{\ell} \}$, this filtration is just the Jordan-Hölder filtration; when $\Lambda =\bar{\Z}_{\ell}$, this filtration is just the Weyl filtration (cf.\cite[B.9-B.10]{Jan}, \cite[Corollary 6.4]{Mat00}). The second assertion follows from \cite[II.2.11]{Jan}.
   \end{proof}

We now return to our setting. Fix a square root of $q$ and a
Borel pair $(T,B)$ of the quasi-split inner form $G^{*}$ of $G$.
Let $\widehat{G}$ be the Langlands dual group of $G$ over
$\Lambda$, equipped with a fixed splitting
$(\widehat{T},\widehat{B},\{X_{\alpha}\})$.
The action of $W_F$ on $\widehat{G}$ factors through
a finite quotient $Q$, and we write
${}^{L}G:=\widehat{G}\rtimes W_{F}$.

Let $\mu \in X_{*}(T)^{+}$, and let $E$ be the reflex field of $\{ \mu\}$. We write $\hat{\mu}\in \bigl(X^{*}(\widehat{T})^{+}\bigr)^{W_E}$
for the character corresponding to $\mu$
(cf. \cite[Lemma 1.1.3]{Kot}), and put
$r_{\mu,G}'\colon=r_{\hat{\mu},\widehat{G}}'$.
By \cite[Lemma 2.1.2]{Kot}, it can be extended to a representation $r'_{\mu, G,E}$ of $\widehat{G}\rtimes W_E$. Let $\Div_{F}^{1}$ and $\Div_{E}^{1}$ be the moduli of Cartier divisors of degree $1$ on the Fargues--Fontaine curve over $F$ and $E$, respectively.
Let $\hck_{G}$ be the local Hecke stack, $\hck_{G,E}\colon= \hck_{G} \times_{\Div_{F}^{1}}\Div_{E}^{1}$ and $\Sat(\hck_{G,E},\Lambda)$ be the Satake sheaves defined in \cite[$\S$VI]{FS}. We write $\mathcal{S}_{\mu,G,E}$ for the sheaf on $\hck_{G,E}$
determined from $r'_{\mu^{-1},G,E}$ via the geometric Satake equivalence in \cite[$\S$VI]{FS}.\footnote{We take $\mu^{-1}$ because of our choice of $\Gr_{G,\mu}$.}


The following lemma can be deduced from Proposition  \ref{prop-highest-rep-restrictolevi} above.
\begin{lem}\label{lem-support-satake-sheaf-levi}
Let $M$ be a standard Levi subgroup of $G$. Consider the closed immersion:
\[\Gr_{M,\le_{M} \mu} \hookrightarrow \Gr_{G,\le \mu}, \]the restriction of the Satake sheaf $\mathcal{S}_{\mu,G,E}$ on $\Gr_{M,\le_{M} \mu}$ is equal to the restriction of the Satake sheaf $\mathcal{S}_{\mu, M,E}[d](d/2)$ on $\Gr_{M,\le_{M} \mu}$ where $d=\langle 2\rho_{G}-2\rho_{M}, \mu\rangle$
\end{lem}
\begin{proof}
From  Proposition \ref{prop-pro-mv-intersection}(\ref{prop-pro-mv-intersection-closed}), we have 
\[S_{P,\le_{M} \mu} \cap \Gr_{G,\le \mu}=\Gr_{M,\le_{M} \mu}.\]
Then by proper base change, the restriction of $\mathcal{S}_{\mu,G,E}$ on $\Gr_{M,\le_{M} \mu}$ is equal to the restriction of $\CT_{P}(\mathcal{S}_{\mu,G,E})$ on $\Gr_{M,\le_{M} \mu}$ where the constant term functor $\CT_{P}$ is defined in \cite[$\S$VI]{FS}. By Geometric Satake equivalence, this corresponds to the restriction of $r'_{\mu^{-1},G,E}$ on $\hat{M}\rtimes W_{E}$ up to some twist. By Proposition \ref{prop-highest-rep-restrictolevi}, we have\[\CT_{P}(\mathcal{S}_{\mu,G,E})|_{\Gr_{M, \le\mu}}= \mathcal{S}_{\mu, M,E}|_{\Gr_{M},\le_{M}\mu}[d](d/2).  \]\end{proof}

\subsubsection{Cohomology of moduli of local shtukas} In this subsection, we review the cohomology of moduli of local Shtukas. Recall that the global Hecke stack(cf. \cite[$\S$3.4]{F2}) $\Heck_{G}$ is the functor that parametrizes, for $S\to \Div_{F}^{1}$ defining a Cartier divisor $S^{\sharp}\subset X_S$, a triple $(\E_{1},\E_{2},f)$ where $\E_{1},\E_{2}$ are $G$-torsors on $X_S$ and $f:\E_1 \dashrightarrow \E_{2}$ is a modification between them.  From \cite[$\S$VII.5]{FS}, we have a fully faithful embedding
\[ \Sat(\hck_{G},\Lambda)\hookrightarrow D_{\blacksquare}(\hck_{G},\Lambda): \Fc \to \Dd (\Fc)^{\vee} \]
and we let $\mathcal{S}'_{\mu,G}=\Dd(\mathcal{S}_{\mu,G})^{\vee} \in D_{\blacksquare}(\hck_G, \Lambda)$. 
We put
$\mathcal{S}'_{\mu,G,E}
=\mathbb{D}(\mathcal{S}_{\mu,G,E})^\vee$
as in \cite[$\S$IX.2]{FS}. We use the same notation $\mathcal{S}'_{\mu,G,E}$ for the pullback. Let  $\Heck_{G,E} = \Heck_G \times_{\Div^{1}_F} \Div^{1}_E$.  Consider the Hecke correspondence over $E$:
\[
\begin{tikzcd}[column sep=large, row sep=large]
  & \Heck_{G,E}
    \arrow[dl, "h_{1,G,E}"']
    \arrow[dr, "h_{2,G,E}"]
  \\
  \Bun_G && \Bun_G \times \Div^{1}_E
\end{tikzcd}
\]
We put
\[
  T_{\mu,G,E}(A)
  =
  h_{2,G,E\natural}
  \bigl(
    h_{1,G,E}^{*}(A)
    \otimes
    \mathcal{S}'_{\mu,G,E}
  \bigr).
\]
Let $[b'],[b]\in B(G)$ and $\mu \in X_{*}(T)^+$ and $K'\subset G_{b'}(F)$ be a compact open subgroup.  We define the cohomology of moduli of local Shtukas $R\Gamma_{c}(G,b,b',\mu)_{K'}$ following \cite{Ima}. We let
\[ R\Gamma_{c}(G,b,b',\mu):=\varinjlim_{K'\subset G_{b'}(F)} R\Gamma_{c}(G,b,b',\mu)_{K'} .  \]By \cite[$\S$IX]{FS}, this is a complex of $G_b(F)\times G_{b'}(F)\times W_E$-modules, where $G_b(F)$ and $G_{b'}(F)$ act smoothly
and $W_E$ acts continuously. For $[b']=1$, we use the notation $R\Gamma_{c}(G,b,\mu) $ for the cohomology of moduli of local Shtukas $R\Gamma_{c}(G,b,1,\mu)$. Moreover, for an open compact subgroup $K\subset G_{b}(F)$, we define $R\Gamma_{c} (G,b',b,\mu)_{K}$ in the symmetric way and  from \cite[Proposition 3.17]{Ima}, we have 
\[ R\Gamma_{c} (G,b,b',\mu) \simeq R\Gamma_{c}(G,b',b,\mu^{-1}).  \]

 For $\pi$ (resp. $\rho$) a smooth representation of $G_{b'}(F)$ (resp. $G_{b}(F)$) on $\Lambda$-modules, we define the $\pi$ (resp. $\rho$)-isotypic part i.e the complexes
\[R\Gamma_{c} (G,b,b',\mu)[\pi]:=R\Gamma_{c} (G,b,b',\mu) \otimes_{\mathcal{H}(G_{b'}(F))} \pi
\]
and
\[R\Gamma_{c} (G,b,b',\mu)[\rho]:=R\Gamma_{c} (G,b,b',\mu) \otimes_{\mathcal{H}(G_{b}(F))} \rho \]
where $\mathcal{H}(G_{b'}(F)):=\mathcal{C}_{c}^{\infty}(G_{b'}(F),\Lambda)$(resp. $\mathcal{H}(G_{b}(F))$) is the smooth Hecke algebra over $\Lambda$.  Similarly, we define the complexes
\[
R\Gamma_{c}^{\flat}(G,b,b',\mu)[\pi]:=R\Hom_{G_{b'}(F)} (R\Gamma_{c}(G,b,b',\mu), \pi)^{\mathrm{sm}}
\]
and 
\[
R\Gamma_{c}^{\flat}(G,b,b',\mu)[\rho]:=R\Hom_{G_{b}(F)} (R\Gamma_{c}(G,b,b',\mu), \rho)^{\mathrm{sm}}
\]
where $R\Hom_{G_{b'}(F)} (-,-)^{\mathrm{sm}}$ (resp. $R\Hom_{G_{b}(F)} (-,-)^{\mathrm{sm}}$)  is the  external Hom in the derived category of smooth $G_{b'}(F)$(resp. $G_{b}(F)$)-representations. From \cite[Remark 4.14]{HI}, we have
\[
R\Gamma_{c}^{\flat} (G,b,b',\mu)[\rho]\simeq \varinjlim_{K'\subset G_{b'}(F)}R\Hom_{G_{b}(F)}(R\Gamma_{c}(G,b,b',\mu)_{K'}, \rho).
\]
We briefly recall some notation concerning modulus
characters following \cite{HI}. For $[b]\in B(G)$,
let $\delta_b\colon G_b(F)\to\Lambda^\times$ be the
character defined in \cite[Definition 3.14]{HI} and $d_b\colon =\langle 2\rho_G,[\nu_b]\rangle$. By \cite[Proposition 4.4]{HI}, we have
\[
R\Gamma_c(\tilde G_b^{>0},\Lambda)
\simeq \Lambda(\delta_b^{-1})[-2d_b].
\]
We use the same notation for Levi subgroups of $G$. 

For $[b]\in B(G)$, let
\[
i^b\colon \Bun_G^{[b]}\hookrightarrow \Bun_G
\]
denote the inclusion of the corresponding Newton stratum.
We use the same notation for its base changes. Then we can express the cohomology of local Shtuka spaces in terms of Hecke operators.
\begin{lem}[{\cite[$\S$IX.3]{FS}}]\label{lem-coh-shtuka-hecke}
     Given a local shtuka datum $(G,b,b',\mu)$ and $\pi$ (resp. $\rho$) an admissible smooth $\Lambda$-representation of $G_{b'}(F)$ (resp. $G_{b}(F)$), let $\Fc_{\pi}$(resp. $\Fc_{\rho}$) be the
lisse-étale $\Lambda$-sheaves defined by $\pi$ (resp. $\rho$) on $\Bun_{G}^{[b']}$ (resp. $\Bun_{G}^{[b]}$). Then there exist isomorphisms
\begin{align*}
    R\Gamma_c(\mathrm{G}, b, b', \mu)[\rho \otimes \delta_b][2d_b] &\simeq i^{b'*} \mathrm{T}_{\mu,G,E} i^{b}_{!}\Fc_{\rho}, \\
    R\Gamma_c^\flat(\mathrm{G}, b, b', \mu)[\rho][-2d_{b'}] &\simeq i^{b'!} \mathrm{T}_{\mu,G,E} i^{b}_{*}\Fc_{\rho} \otimes \delta_{b'},
\end{align*}
of complexes of $\mathrm{G}_{b'}(F) \times W_{E}$-modules and isomorphisms
\begin{align*}
    R\Gamma_c(\mathrm{G}, b, b', \mu)[\pi \otimes \delta_{b'}][2d_{b'}] &\simeq i^{b*} \mathrm{T}_{\mu^{-1},G,E} i^{b'}_{!}\Fc_{\pi}, \\
    R\Gamma_c^\flat(\mathrm{G}, b, b', \mu)[\pi][-2d_b] &\simeq i^{b!} \mathrm{T}_{\mu^{-1},G,E} i^{b'}_{*}\Fc_{\pi} \otimes \delta_{b},
\end{align*}
of complexes of $\mathrm{G}_{b}(F) \times W_{E}$-modules. Moreover, these complexes are valued in smooth
admissible representations.
\end{lem}

Now we explain how to deduce some new cases of the Harris–Viehmann conjecture in the Hodge–Newton decomposable case from the results in $\S$\ref{sec:Para}.

Let  $P$ be a  parabolic subgroup with a Levi decomposition $P=U\rtimes M$ where $U=R_{u}(P)$ and $M$ is the Levi quotient. Following \cite[\S 3.1]{HI}, let $\delta_P$ denote
the modulus character of $P(F)$ and $\bar{\delta}_P$ the induced character of $M^{\ab}(F)$. For $[b_M]\in B(M)$, we denote by $\delta_{P,b_M}$
the composition \[M_{b_M}(F) \to (M^{\ab})_{b_{M^{\ab}}}(F) \simeq M^{\ab}(F) \stackrel{\bar{\delta}_{P}}{\to} \Lambda^{\times} \]where $[b_{M^{\ab}}]$ is the image of $[b_{M}]$ in $B(M^{\ab})$. 


Back to our case,  $[b']\in B(G)$ is non-basic and $M$ contains the centralizer of $w_{0}[\nu_{b'}]$. Let $b'_{M}$ be a reduction of $b'$ to $M$ and let $g\in G_{b'}(F)$ act on $\tilde{G}_{b', U}^{>0}$  by the conjugation right action $u\to g^{-1}ug$. By \cite[Proposition 4.5]{HI}, the cohomology of $\tilde{G}^{>0}_{b',U}$ is just the character $\delta_{P,b'_M}$ up to some shift:
\begin{equation}\label{eqn:coho of unipotent part}
    f_{b',U !} \Lambda =\Lambda(\delta_{P,b'_M})[2d_{P,b'_M}]
\end{equation}
with left $G_{b'}(F)$-action and $d_{P,b'_M}=\langle 2\rho_{G} -2\rho_{M}, \Av_{M}([\nu_{b'_M}])\rangle$. In particular, under the canonical identification
$G_{b'}(F)\simeq M_{b'_M}(F)$, we have
\[
\delta_{P,b'_M}=\delta_{b'}^{-1}\otimes\delta_{b'_M}
\]
by \cite[Propositions 4.4 and 4.5]{HI}.

Assume that $G$ is quasi-split, $[b], [b']\in B(G)$, $\Gr_{G,\mu,b}^{[b']} \ne \emptyset$ and the triple $(G, b',\delta)$ with $\delta=[\nu_b]-w_{0}\mu^{\diamond}$ is Hodge-Newton decomposable, we can find  a Levi subgroup $M$ containing the  centralizer of $w_{0}[\nu_{b'}]$ and reductions $b_{M}, b'_{M}$ of $b$ and $b'$  satisfying the condition in Lemma \ref{lem-HN-decomp-HN-reducible}. 

\begin{prop}\label{prop-para-ind-coh}
       We have an isomorphism
    \[R\Gamma_{c}(G,b,b',\mu) \simeq  \ind_{P_{b}(F)}^{G_{b}(F)} R\Gamma_{c}(M,b_{M},b_{M}',\mu) \otimes \delta_{P,b'_{M}}[d+2d_{P,b'_M}]\otimes\|\cdot\|^{d/2} \]which is compatible with the action of $G_{b'}(F)\simeq M_{b'_M}(F)$ and $W_{E}$. Here $d=\langle2\rho_{G}-2\rho_{M}, \mu\rangle$. In particular, if $M$ contains the centralizer of $w_{0}[\nu_{b}]$,  we have
    \[R\Gamma_{c}(G,b,b',\mu) \simeq  R\Gamma_{c}(M,b_{M},b_{M}',\mu) \otimes \delta_{P,b'_{M}}[d+2d_{P,b'_M}]\otimes\|\cdot\|^{d/2}.
\] 
\end{prop}
\begin{proof}
From Proposition \ref{prop-parabolic-induction-shtuka-qsplit}, 
we have isomorphisms:
\begin{align*}
    \Sht(G,b,b',\mu)_{\infty} \simeq  \Sht(P,b_{P},b_{P}',\mu)_{\infty} \times^{\underline{P_{b}(F)}} \underline{G_{b}(F)}
\end{align*}and
\begin{align*}
     \Sht(P,b_{P},b_{P}',\mu)_{\infty} \simeq \Sht(M, b_{M}, b_{M}', \mu)_{\infty} \times \tilde{G}^{>0}_{b',U}
\end{align*}

For a compact open subgroup $K\subset G_{b'}(F)\simeq M_{b'_{M}}(F)$, we write $\Sht(P,b_{P},b_{P}',\mu)_{K}=\Sht(P,b_{P},b_{P}',\mu)_{\infty}/K $ for the moduli of $P$-shtukas with $K$-level structure.
\begin{align*}
  \varinjlim_{K\subset G_{b'}(F)}  R\Gamma_{c}(G,b,b',\mu)_{K} &\simeq \ind_{P_{b}(F)}^{G_{b}(F)} (\varinjlim_{K\subset G_{b'}(F)} R\Gamma_{c}(\Sht(P,b_{P},b_{P}',\mu)_{K}, \mathcal{S}'_{\mu,G,E})) \\
  & \simeq  \ind_{P_{b}(F)}^{G_{b}(F)} ( \varinjlim_{K\subset M_{b'_M}(F)}  R\Gamma_{c}(\Sht(M,b_{M},b'_{M},\mu)_{K}, \mathcal{S}'_{\mu, G,E}))\otimes  \delta_{P,b'_M}[2d_{P,b'_M}]                             \\
    & \simeq \ind_{P_{b}(F)}^{G_{b}(F)} ( \varinjlim_{K\subset M_{b'_M}(F)} R\Gamma_{c}(M,b_{M},b_{M}',\mu)_{K})\otimes \delta_{P,b'_M}[d +2d_{P,b'_M}] \otimes \| \cdot \|^{d/2}
\end{align*}where the first isomorphism follows from Proposition \ref{prop-parabolic-induction-shtuka-qsplit}, the second isomorphism follows from 
Proposition \ref{prop-parabolic-induction-shtuka-qsplit}, the projection formula and formula (\ref{eqn:coho of unipotent part}) and the third isomorphism 
follows from Lemma \ref{lem-support-satake-sheaf-levi}.

 \end{proof}

 Then we get a new case of the Harris-Viehmann conjecture.

 \begin{thm}\label{thm-harris-vie-conj-hodge-newton}
Let $\rho$ be a smooth representation of $G_{b'}(F)$ which can be also seen as a smooth representation of $M_{b'_M}(F)$ via the canonical isomorphism $G_{b'} \cong M_{b'_M}$.  We have isomorphisms
\begin{align*}
R\Gamma_{c} (G,b,b',\mu)[\rho\otimes \delta_{b'}] & \cong 
\ind_{P_{b}(F)}^{G_{b}(F)} R\Gamma_{c} (M,b_{M},b'_{M},\mu)[\rho \otimes \delta_{b'_M} ] \otimes || \cdot ||^{\frac{d}{2}}[d+2d_{P,b'_M}] \\
R\Gamma_{c}^{\flat}(G,b,b',\mu)[\rho]\otimes \delta_{b}^{-1} & \cong 
\ind_{P_{b}(F)}^{G_{b}(F)}( R\Gamma_{c}^{\flat} (M,b_{M},b'_{M},\mu)[\rho]\otimes \delta_{b_M}^{-1}) \otimes || \cdot ||^{\frac{d}{2}}[-d-2d_{P,b'_M}]  
\end{align*}
as objects in the derived category of $G_{b}(F) \times W_{E}$-representations, where $G_{b}(F)$ acts smoothly and $W_{E}$ acts continuously. \end{thm}

 \begin{proof}
 For the first isomorphism, it follows from Proposition \ref{prop-para-ind-coh} and $\delta_{P,b'_M}=\delta_{b'}^{-1}\otimes\delta_{b'_M}$. For the second isomorphism, it follows from Proposition \ref{prop-para-ind-coh} and similar calculation in the proof of \cite[Theorem 4.13]{HI}.

 \end{proof}

\subsection{A proof of \texorpdfstring{\cite[Conjecture 7.3]{CFS}}{}}
\subsubsection{Review of $\ell$-adic sheaves on small $v$-stacks}
Let $\ell$ be a prime number different from $p$ and let $\Lambda$ be a $\Z_{\ell}$-algebra. We equip $\Lambda$ with the condensed ring structure given by $\Lambda_{\mathrm{disc}}\otimes_{{\Z_{\ell,\mathrm{disc}}}}\Z_{\ell}$.

For $X$ a small $v$-stack, let $\Dc_{\blacksquare}(X,\Lambda)$ be the derived category of solid sheaves with $\Lambda$-coefficients (cf. \cite[Definition VII.1.17]{FS}). For a morphism $f:X\to Y$ of small $v$-stacks, we write $f_{\blacksquare}^{*}$ and $f_{\blacksquare,*}$ for the pullback
and pushforward on solid sheaves, respectively. We write
 $f_{\natural}=f_{\blacksquare,\natural}$ for the natural pushforward which is the left adjoint to $f_{\blacksquare}^{*}$ constructed in
\cite[Proposition VII.3.1]{FS}.  Let $f\colon X\to \Spd \C_{p}$ be the structure map. For $\Fc \in \Dc_{\blacksquare}(X,\Lambda)$, we put \[R\Gamma(X,\Fc):=f_{v*}\Fc .\] By \cite[Proposition VII.2.1]{FS}, we have $R\Gamma(X,\Fc)\simeq f_{\blacksquare,*}\Fc $.

For an Artin $v$-stack $X$, let $\Dc_{\lis}(X,\Lambda)\subset \Dc_{\blacksquare}(X,\Lambda)$ be the full subcategory of lisse-\'etale sheaves defined in
\cite[Definition VII.6.1]{FS}. For a morphism $f:X\to Y$ of
Artin $v$-stacks, we write $f_{\lis,*}$ for the lisse-\'etale pushforward.

Let $X$ be an Artin $v$-stack, and let
$f\colon X\to Y$ be a cohomologically smooth morphism. We put 
\[ D_{f} :=(\varprojlim Rf^{!}(\Z/\ell^{n}\Z))\otimes_{\Z_\ell}^{\blacksquare} \Lambda. \]For $\Fc\in\Dc_{\blacksquare}(X,\Lambda)$, we put
\[
    f_{\blacksquare, !}(-):=
    f_{\natural}\bigl(
        -\otimes_{\Lambda}^{\blacksquare}
        D_{f}^{-1}
    \bigr)
    \in\Dc_{\blacksquare}(Y,\Lambda),\quad f_{\blacksquare}^{!}(-):=f^{*}_{\blacksquare}(-)\otimes_{\Lambda}^{\blacksquare} D_{f}.
\]In particular, if $Y=\Spd \C_p$, we put
\[   R\Gamma_{c}(X,\Fc):=f_{\blacksquare,!}\Fc.     \]

To use the six-functor formalism, we also need the category
\[
    \Dc(X,\Lambda):=\Dc_{\rel}(X,\Lambda)
\]
of relative sheaves defined in \cite[Definition 4.1.5]{HM26}, based on Scholze's theory of motivic sheaves(cf. \cite{Sch3},\cite{Sch4}). We use the usual notation for the six functors in this formalism.

By \cite[Proposition 4.1.9]{HM26} and \cite[Proposition 3.15 and 3.16]{Mann}, for every small $v$-stack $X$, there is a natural realization functor
\[ \rho_{X}\colon \Dc_{\rel}(X,\Lambda) \to \Dc_{\blacksquare}(X,\Lambda) \]
which preserves all small colimits, is symmetric monoidal and is compatible with all pullbacks and base change in $\Lambda$. Then in the solid and lisse-\'etale setting, we omit the subscripts $\blacksquare$ and $\lis$ for pullbacks.

We also use the following result due to \cite{GH26}.



\begin{prop}[{cf. \cite{GH26}}]\label{prop-compatibility-hecke-operator}
   The realization functor $\rho_{\Bun_{G}}$ induces a symmetric monoidal equivalence of categories
   \[\Dc(\Bun_{G},\Lambda) \simeq \Dc_{\lis}(\Bun_{G},\Lambda),    \]which is compatible with the Hecke operators constructed in \cite[$\S$IX]{FS} and
\cite[$\S$4.5]{HM26}.
\end{prop}

For $[b]\in B(G)$, the realization functor induces an equivalence $\Dc(\Bun_{G}^{[b]},\Lambda) \simeq \Dc_{\lis}(\Bun_{G}^{[b]},\Lambda)$ and by the uniqueness of adjoint functors, we have $i^{b}_{\lis,*}=i^{b}_{*}$ via  the equivalence. In  the following, we use the same notation for
a relative sheaf and its realization whenever there is no confusion.

\subsubsection{Supercuspidal part of the cohomology of some $p$-adic period domains}

In this subsection, we assume $\mu$ is minuscule,
$[b]\in B(G,\mu)$ is basic and $B(G,\mu)$ is fully Hodge-Newton decomposable. Let $\Lambda = \Qlbar $ and $\pi$ be a smooth representation of $G(F)$ with coefficients in $\Qlbar$. Following \cite{Sch1}, we can construct  a $v$-sheaf $\Gc_{\pi}$
over $\Fc(G,  \mu, b)_{ \C_p}^{a,\diamond}$, defined by
\[
\Gc_{\pi}(U)
=
\Cont_{G(F)}
\bigl(\lvert U\times_{\Fc(G,  \mu, b)_{ \C_p}^{a,\diamond}}\mathcal{M}(G,b,\mu)_{\infty,\C_p}^{\diamond} \rvert,\pi\bigr)
\]
for any $U\to \Fc(G,  \mu, b)_{ \C_p}^{a,\diamond}$. Here the topology of $\pi$ is just $\pi=\pi_{\mathrm{disc}}\otimes_{\Qlbar, \mathrm{disc}} \Qlbar$.

Let $\Fc_{\pi} \in \Dc_{\lis}(\Bun_{G}^{[1]},\Qlbar) $ be the sheaf associated with $\pi$. Then we have $\Gc_{\pi}=f^{*}\Fc_{\pi}$ where  \[f: \Fc(G, \mu,b)_{\C_p}^{a,\diamond} \to [*/\underline{G(F)}]\] is induced by the period map $\mathcal{M}(G,b,\mu)_{\infty,\C_p}^{\diamond} \to \Fc(G, \mu,b)_{\C_p}^{a,\diamond} $. We consider the two cohomology complexes:
  \[ R\Gamma_{c}( \Fc(G,  \mu, b)_{ \C_p}^{a,\diamond}, \Gc_{\pi}) ,   \, \, R\Gamma( \Fc(G,  \mu, b)_{ \C_p}^{a,\diamond}, \Gc_{\pi})  \]

  For $[b_1],[b_2] \in B(G)$, let
$\Heck_{G,\mu,E}^{[b_1],[b_2]}\subset\Heck_{G,E}$ denote the substack
of triples $(\E_1,\E_2,f)$ such that
$\E_1\in\Bun_G^{[b_1]}(S)$, $\E_{2} \in \Bun_{G}^{[b_2]}(S)$ and $f:\E_{1}\dashrightarrow \E_{2}$ is a modification of type $\mu$ for any morphism $S\to \Div_{E}^1$. Then $\Heck_{G,\mu^{-1},E}^{[1],[b]} \simeq [ \Fc(G,\mu,b)^{a}_{\Div_E ^1}/\underline{G_{b}(F)}]$ and we have  the following commutative diagrams with squares Cartesian:
\[\begin{tikzcd}
{\Fc(G,\mu,b)^{a,\diamond}_{\C_p}}
    \arrow[r] \arrow[d,"q"']
&
{\Fc(G,\mu)^{\diamond}_{\C_p}}
    \arrow[r] \arrow[d]
&
\Spd \C_p \arrow[d,"b"]
\\
{\Heck_{G,\mu^{-1},E}^{[1],[b]}}
    \arrow[r]
    \arrow[rr,bend left=20,dashed, "g_1"]
    \arrow[dd,"f_1"']
&
{[\Fc(G,\mu)^{\diamond}_{\Div_E^1}/\underline{G_b (F)}]}
    \arrow[d] \arrow[r]
&
{\Bun_G^{[b]}\times\Div_E^1}
    \arrow[d, "(i^{b}\times \id )"]
\\
&
{\Heck_{G,\mu^{-1},E}}
    \arrow[d,"h_1"] \arrow[r,"h_2"]
&
{\Bun_G\times\Div_E^1}
\\
{\Bun_G^{[1]}} \arrow[r,"i^{1}"]
&
\Bun_G
&
\end{tikzcd}\]

Let $\Gc_{\pi}':=f_1^*\Fc_\pi$, so that
$q^*\Gc'_\pi =\Gc_\pi$ and   $\Gc_{\pi}' \in \Dc_{\lis}(\Heck_{G,\mu^{-1},E}^{[1],[b]},\Qlbar)$. As $\mu$ is minuscule, the Satake sheaf $ S_{\mu^{-1},G,E}$ is isomorphic to $\Qlbar[d_{\mu}](d_{\mu}/2) $ where $d_{\mu}=\langle 2\rho_{G},\mu \rangle$, and the lisse-\'etale Hecke operator
is given by 
\[  T_{\mu^{-1},G,E}(-)=h_{2\blacksquare, !}h_{1}^{*}(-)[d_{\mu}](\frac{d_{\mu}}{2} ) .  \]
By proper base change and Proposition \ref{prop-compatibility-hecke-operator}, we have
\begin{align*}
  R\Gamma_c(\Fc(G,\mu,b)_{\C_p}^{a,\diamond},\Gc_\pi)
  &\simeq (i^b\times\id)^*
  T_{\mu^{-1},G,E}(i^1_!\Fc_\pi)
  [-d_\mu](-d_\mu/2) \\
  &\simeq (i^b\times\id)^*h_{2,*}h_1^*i^1_!\Fc_\pi
\end{align*}
 in the derived category of $G_{b}(F)\times W_{E}$-representations, where $G_{b}(F)$ acts smoothly and  $W_{E}$ acts continuously by  \cite[Corollary VII 2.7]{FS} and \cite[Proposition 4.3.4]{HM26}.



Now we focus on the $v$-cohomology $R\Gamma( \Fc(G,  \mu, b)_{ \C_p}^{a,\diamond}, \Gc_{\pi}) $, it is a complex of solid $G_{b}(F)$-representation by solid base change(cf. \cite[Proposition VII.2.4]{FS}). In fact, we have
\[ R\Gamma( \Fc(G,  \mu, b)_{ \C_p}^{a,\diamond}, \Gc_{\pi}) \simeq   g_{1\blacksquare, *} \Gc'_{\pi}  \]as solid representations of $G_{b}(F)\times W_{E}$.

We now forget the $W_{E}$-action on these two cohomology complexes. Let $x\colon \Spd \C_p \to \Div_{E}^1$ be the geometric point. We use the same notation for the maps and sheaves obtained by base change along $x$. After taking the smooth vectors of $R\Gamma( \Fc(G,  \mu, b)_{ \C_p}^{a,\diamond}, \Gc_{\pi}) $, we have the following result.
 
\begin{lem}\label{lem-smooth-vector}
We have an isomorphism:
\[    R\Gamma(\Fc(G,  \mu, b)_{ \C_p}^{a,\diamond},\Gc_\pi)^{\mathrm{sm}}  \simeq  i^{b*}h_{2*}h_{1}^{*}i_{*}^{1}\Fc_{\pi}
\]as a complex of smooth $G_{b}(F)$-representations.
\end{lem}
\begin{proof}
Notice that the right adjoint $(-)_{\lis}$ to the inclusion
\[
  \Dc_{\lis}([\Spd\C_p/\underline{G_b(F)}],\Qlbar)
  \subset
  \Dc_{\blacksquare}([\Spd\C_p/\underline{G_b(F)}],\Qlbar)
\]
is taking the smooth vectors. Then, by the definition of the lisse-\'etale pushforward,
we have
\begin{align*}
  R\Gamma(\Fc(G,\mu,b)_{\C_p}^{a,\diamond},
  \Gc_\pi)^{\mathrm{sm}}
  &\simeq (g_{1,\blacksquare,*}\Gc'_\pi)_{\lis}\\
  &\simeq g_{1,\lis,*}\Gc'_\pi\\
  &\simeq i^{b*}T_{\mu^{-1},G,E} i^{1}_{\lis,*}(\Fc_\pi)[-d_{\mu}](-\frac{d_{\mu}}{2}) \\
  &\simeq i^{b*} h_{2*}h_{1}^{*}i^{1}_{*}\Fc_{\pi}.
\end{align*}
The third isomorphism follows from smooth base change
(cf. \cite[Lemma 1.6]{Ima}) and $h_{2\lis, *}=h_{2\blacksquare,!}$ since $h_{2}$ is proper and cohomologically smooth. The last isomorphism  follows from
Proposition \ref{prop-compatibility-hecke-operator}.

\end{proof}

Now we give the details of the proof of \cite[Conjecture 7.3]{CFS}.
\begin{thm}[{\cite[Conjecture 7.3]{CFS}}]\label{CFS-conj}
    If $B(G,\mu)$ is fully Hodge-Newton decomposable,  the natural map \[R\Gamma_{c}(\Fc(G,  \mu, b)_{ \C_p}^{a,\diamond},\Gc_\pi)_{\mathrm{cusp}} \to R\Gamma(\Fc(G,\mu, b)_{\C_p}^{a,\diamond},\Gc_\pi)^{\mathrm{sm}}_{\mathrm{cusp}}\]is an isomorphism in the derived category of smooth representations of $G_{b}(F)$ with $\Qlbar$-coefficients. Here $(-)_{\mathrm{cusp}}$ is the supercuspidal part of the smooth representation.
\end{thm}

\begin{proof}
We may reduce to the case when $G$ is quasi-split. By the description of compactly supported cohomology above and
Lemma \ref{lem-smooth-vector}, the natural map
\[
  R\Gamma_c(\Fc(G,\mu,b)_{\C_p}^{a,\diamond},\Gc_\pi)
  \to
  R\Gamma(\Fc(G,\mu,b)_{\C_p}^{a,\diamond},
  \Gc_\pi)^{\mathrm{sm}}
\]
is identified with the realization of
\[
  i^{b*}h_{2,*}h_1^*i^1_!\Fc_\pi
  \to
  i^{b*}h_{2,*}h_1^*i^1_*\Fc_\pi.
\]Using the semiorthogonal decomposition of
$\Dc(\Bun_G,\Qlbar)$ indexed by the Newton strata, we have a finite filtration of the cofiber of the
latter morphism with graded pieces $i^{b*} h_{2*} h_{1}^{*} i^{b'}_{!} i^{b'*} i^{1}_{*}\Fc_{\pi}$ indexed by the non-basic classes $[b']\in B(G)$ such that $\Fc(G,\mu,b)^{[b']}\ne\emptyset$. Let $A =i^{b'*} i^{1}_{*}\Fc_{\pi} \in \Dc(\Bun_{G}^{[b']},\Lambda)$. From Proposition \ref{prop-para-induction-gra-quasi-split}, we can find  a proper Levi subgroup $M$  and 
reductions $b_{M}, b'_{M}$ of $b$ and $b'$ as in Lemma \ref{lem-HN-decomp-HN-reducible}, such that we have an isomorphism
\[ [\Fc(M,\mu,b_{M})^{[b'_{M}]}_{\Div^1_{E}}/\underline{P_{b}(F)}] \stackrel{\simeq}{\to}\Heck_{G,\mu^{-1},E}^{[b'],[b]}, \]
which fits into the following commutative diagram:
\[
\begin{tikzcd}
{\Heck_{M,\mu_{M}^{-1},E}^{[b'_{M}],[b_{M}]}} \arrow[d]
& {[\Fc(M,\mu,b_{M})^{[b'_{M}]}_{\Div_{E}^{1}}/\underline{P_{b}(F)}]}
  \arrow[l, "p_{2}"'] \arrow[r, "\simeq"] \arrow[d]
& {\Heck_{G,\mu^{-1},E}^{[b'],[b]}} \arrow[d] \\
{\Bun_{M}^{[b'_M]}}
& {\Bun_{P}^{[b_{P}']}} \arrow[l] \arrow[r, "\simeq"]
& {\Bun_{G}^{[b']}}
\end{tikzcd}.
\]
Let $A_{M} \in \Dc(\Bun_{M}^{[b'_{M}]},\Qlbar)$ be the corresponding object
under the equivalence
\[
\Dc(\Bun_{M}^{[b'_{M}]},\Qlbar) \simeq \Dc(\Bun_{G}^{[b']},\Qlbar), 
\]
and let $\Fc_{A} \in \Dc(\Heck_{G,\mu^{-1},E}^{[b'],[b]} , \Qlbar) $ and $\Fc_{A_M} \in \Dc(\Heck_{M,\mu_{M}^{-1},E}^{[b'_{M}],[b_{M}]}, \Qlbar)$ denote the pullbacks of
$A$ and $A_M$, respectively. Then $\Fc_{A} \simeq  p_{2}^{*} \Fc_{A_M}$ over $[\Fc(M,\mu,b_{M})^{[b'_{M}]}_{\Div^1_E}/\underline{P_{b}(F)}]$. Moreover, by proper base change, we have
\[
  i^{b*}h_{2,*}h_1^*i^{b'}_{!}A
  \simeq x^*f_{b',b,!}\Fc_A,
\]
where $x^*$ denotes pullback along $\id\times x $. And we have the following commutative diagram with the left square Cartesian:
\[\begin{tikzcd}
{\Heck_{M,\mu_{M}^{-1},E}^{[b'_{M}],[b_{M}]}} \arrow[d, "f_{b'_{M},b_{M}}"] & {[\Fc(M,\mu,b_{M})^{[b'_{M}]}_{\Div_E^1}/\underline{P_{b}(F)}]} \arrow[l, "p_{2}"'] \arrow[r, "\simeq "] \arrow[d] & {\Heck_{G,\mu^{-1},E}^{[b'],[b]}} \arrow[d, "f_{b',b}"] \\
{[*/\underline{M_{b_M}(F)}]\times \Div_{E}^1}                     & {[*/ \underline{P_{b}(F)}]\times \Div_{E}^1} \arrow[l, "p_{1}\times \id"'] \arrow[r, "q_{1}\times \id "] \arrow[l]                & {[*/\underline{G_{b}(F)}]\times\Div_{E}^1}            
\end{tikzcd}. \]
Then applying proper base change to the left Cartesian diagram above,  we have \[x^{*}f_{b',b,!} \Fc_{A}
          \simeq x^{*}(q_{1}\times \id)_{!} (p_{1}\times \id)^{*} f_{b'_{M}, b_{M}, !} \Fc_{A_M}. \] 
After applying the realization functor, from \cite[Proposition 5.4.4]{HM}, we have  \[ x^{*}f_{b',b,!} \Fc_{A} \simeq \ind_{P_{b}(F)}^{G_{b}(F)} (x^{*}f_{b'_{M}, b_{M}, !} \Fc_{A_M}) \] as complexes of smooth $G_b(F)$-representations. So we deduce that the supercuspidal parts of the two cohomology complexes coincide.
 \end{proof}

\begin{rmk}
  In \cite{CFS}, the authors regard the cohomology $R\Gamma (\Fc(G,\mu,b)_{\C_p}^{a,\diamond}, \Gc_\pi)$ as a complex of smooth $G_{b}(F)$-representations. However, when the topology is taken into account, the $G_b(F)$-action need not be smooth. Here we express the two cohomology complexes in terms of Hecke operators up to some twists and shifts defined in \cite{HM26} rather than the Hecke operators for lisse-\'etale sheaves defined in \cite{FS} because we need to use six functor formalism to establish the existence of $f_{b',b,!}$ for $f_{b',b}\colon  \Heck_{G,\mu^{-1},E}^{[b'],[b]} \to [\Div_{E}^{1}/\underline{G_{b}(F)}]$.  
\end{rmk}

\subsection{Zelevinsky duality on some basic local Shtuka space}
In this subsection, we study Zelevinsky duality on some basic local Shtuka space and generalize some results  \cite[Theorem 1.1]{Ham} in Hamann's paper to the non-minuscule case.

Let $[b]\in B(G)$ and $G_{b}$ be the automorphism group of the associated $G$-isocrystal. Let $D(G_{b}(F),\Qlbar)^{\omega}$ be the compact objects of $D(G_{b}(F),\Qlbar)$. And we write
$\Dd_{G_{b}}(-)$ for Bernstein’s cohomological duality on $D(G_{b}(F),\Qlbar)^{\omega}$. 

\begin{prop}\label{prop-BZ-duality}
    For a basic local Shtuka datum $(G,b,\mu)$ such that the Kottwitz set $B(G,\mu)$ is fully Hodge-Newton decomposable and $\pi$(resp. $\rho$) a supercuspidal representation of $G(F)$(resp. $G_{b}(F)$), we have isomorphisms:
    \[ \Dd_{G_b}(R\Gamma_{c}(G,b,\mu)[\pi])=R\Gamma_{c}(G,b,\mu)[\Dd_{G}(\pi)] \]and \[\Dd_{G}(R\Gamma_{c}(G,b,\mu)[\rho])=R\Gamma_{c}(G,b,\mu)[\Dd_{G_b}(\rho)]\]as complexes of $G_{b}(F)\times W_{E}$ and $G(F) \times W_{E}$-modules, respectively,  where $G_{b}(F)$ and $G(F)$ act smoothly and $W_{E}$ acts continuously. 
\end{prop}

\begin{proof}
    We follow Hamann’s strategy.  And we only prove the first isomorphism while the second remains the same. Let $\Dd_{BZ}$ be the Bernstein-Zelevinsky duality on the compact objects $D_{\lis}(\Bun_{G},\Qlbar)^{\omega}$ which is constructed in \cite[$\S$V.5, $\S$VII.7]{FS}. By \cite[Proposition VII.7.6]{FS}, we have an isomorphism \begin{equation}\label{eq-BZ-basic} \Dd_{BZ}i^{b}_{!}(A)\simeq i^{b}_{!}\Dd_{G_b}(A), \end{equation}for any basic $[b]\in B(G)$ and any $A\in D(G_b(F),\Qlbar)^\omega \simeq D_{lis}(\Bun_G^{[b]},\Qlbar)^\omega$. Then we have an isomorphism\begin{align*}   \Dd_{G_b}(R\Gamma_{c}(G,b,\mu)[\pi])&\cong \Dd_{G_b} (i^{b*}T_{\mu^{-1}} i^{1}_{!} \Fc_{\pi})  \\  &\cong i^{b*} \Dd_{BZ}(T_{\mu^{-1}} i^{1}_{!} \Fc_{\pi})  \\  &\cong i^{b*} T_{\mu^{-1}}  \Dd_{BZ}( i^{1}_{!} \Fc_{\pi}) \\ & \cong i^{b*} T_{\mu^{-1}} i^{1}_{!} \Fc_{\Dd_{G}(\pi)}  \\ & \cong R\Gamma_{c}(G,b,\mu)[\Dd_{G}(\pi)] \end{align*} where the second isomorphism follows from Lemma \ref{lem-sheaf-support} and \eqref{eq-BZ-basic}, the third isomorphism follows from the fact that $\Dd_{BZ}$ commutes with the Hecke operator $T_{\mu^{-1}}$(cf. \cite[Theorem I.7.2]{FS}) and the fourth isomorphism follows from \eqref{eq-BZ-basic}.
    
\end{proof}

 \begin{lem}\label{lem-sheaf-support}
     For a basic local Shtuka datum $(G,b,\mu)$ such that $B(G,\mu)$ is fully Hodge-Newton decomposable and $\pi$ (resp. $\rho$) a supercuspidal representation of $G(F)$ (resp. $G_{b}(F)$), the objects 
     \[T_{\mu^{-1}} i^{1}_{!}\Fc_\pi
     \]and \[T_{\mu} i^{b}_{!}\Fc_\rho \]
in $D_{lis}(\Bun_{G},\Lambda)$ are concentrated in the open Newton-strata $\Bun_G^{[b]}$ and $\Bun_{G}^{[1]}$,  respectively.

 \end{lem}
 \begin{proof}
     It follows from the same argument in the proof of \cite[Corollary 2.2]{Ham} and Proposition \ref{prop-para-ind-coh}. 
 \end{proof}

\begin{rmk}\label{rmk-BZ-duality}
     By the same argument in \cite[$\S$3]{Ham}, we can use Proposition \ref{prop-BZ-duality} to generalize \cite[Theorem 1.2]{Ham} to the non-minuscule case.
\end{rmk}

\section*{Acknowledgements}I am grateful to my advisor, Xu Shen, for suggesting the problem \cite[Conjecture 7.3]{CFS} that motivated this work, and for his constant encouragement and guidance. I would like to thank Laurent Fargues, Miaofen Chen, Naoki Imai, Ian Gleason, Yuanyang Jiang for helpful discussions. I would also like to thank Naoki Imai for carefully reading an earlier version of this paper and for helpful comments that improved the exposition, and Ian Gleason for answering my questions about their work on relative sheaves.

\section*{AI disclosure}The main results of this paper were obtained, and the manuscript was written, in 2025, without the use of AI tools. AI was later used to correct grammar, to polish the language and to assist with the literature search. Before posting, the author also used AI to check the mathematical content for clarity and correctness. The author takes full responsibility for the entire paper.
\bibliographystyle{amsalpha}

\end{document}